\documentclass[11pt,a4paper]{article}
\usepackage[T1]{fontenc}
\usepackage[utf8]{inputenc}
\usepackage{lmodern}
\usepackage[margin=25mm,headheight=15pt]{geometry}
\usepackage{amsmath,amssymb,amsthm,mathtools}
\usepackage{microtype}
\usepackage{booktabs,array}
\usepackage{enumitem}
\usepackage{fancyhdr}
\usepackage[hidelinks]{hyperref}
\hypersetup{pdftitle={Mutation-invariant radical pairings for skew-symmetrizable matrices},pdfauthor={Guanghui Zhang}}
\fancypagestyle{plain}{\fancyhf{}\fancyfoot[C]{\thepage}}
\numberwithin{equation}{section}
\newtheorem{maintheorem}{Theorem}

\newtheorem{theorem}{Theorem}[section]
\newtheorem{proposition}[theorem]{Proposition}
\newtheorem{lemma}[theorem]{Lemma}
\newtheorem{corollary}[theorem]{Corollary}
\theoremstyle{definition}
\newtheorem{definition}[theorem]{Definition}
\newtheorem{example}[theorem]{Example}
\theoremstyle{remark}
\newtheorem{remark}[theorem]{Remark}
\newcommand{\Z}{\mathbb Z}
\newcommand{\F}{\mathbb F}
\newcommand{\BD}{\mathcal B_D}
\newcommand{\LL}{\mathcal L}
\newcommand{\RR}{\mathcal R}
\newcommand{\QQ}{\mathcal Q}
\newcommand{\trans}{^{\mathsf T}}
\newcommand{\ip}[1]{[#1]_+}
\DeclareMathOperator{\diag}{diag}
\DeclareMathOperator{\rad}{rad}
\DeclareMathOperator{\rank}{rank}
\DeclareMathOperator{\SNF}{SNF}
\DeclareMathOperator{\Arf}{Arf}
\DeclareMathOperator{\Barcode}{Bar}
\DeclareMathOperator{\sgn}{sgn}
\DeclareMathOperator{\lcm}{lcm}
\DeclareMathOperator{\adj}{adj}
\setlist[enumerate]{label=\textup{(\roman*)},leftmargin=*,itemsep=2pt,topsep=4pt}
\allowdisplaybreaks[1]

\title{Mutation-invariant Radical Pairings for Skew-symmetrizable Matrices}
\author{Guanghui Zhang\\[3pt]
\small School of Mathematics and Physics, Suqian University,\\
\small Suqian, Jiangsu 223800, China\\
\small\texttt{zghui@squ.edu.cn}}
\date{}

\begin{document}
\maketitle

\begin{abstract}
Let $B$ be a skew-symmetrizable integer matrix with positive integral diagonal
symmetrizer $D$. For each prime $p$, grouping the indices by the $p$-adic
valuations of the diagonal entries of $D$ gives an alternating form on each
layer. We construct bilinear pairings between the radicals of consecutive
occupied layers and prove that mutation preserves all these pairings
simultaneously, with a single isometry at each layer. For fixed $D$, the
interval multiplicities of a type-$A$ quiver representation with alternating
orientation classify the resulting systems of alternating forms and pairings.
Every representation over $\F_p$ with vertex dimensions $r_j\le n_j$
and $n_j-r_j$ even at each layer of size $n_j$ occurs on complete acyclic
support, and these conditions are necessary. We exhibit two matrices with
integrally congruent skew forms whose systems are isomorphic on each adjacent
pair of layers, even after the binary quadratic refinements are included.
The two images in the dual of the middle radical span a line for one matrix
and a plane for the other. At $p=2$, the compatible pairings and quadratic
refinements determine the Casals--Huang--Ma determinant residue modulo four
for fixed $D$. When all layers are nonsingular, the formula uses the odd
part of $\det D$.
\end{abstract}



\section{Introduction}
\label{sec:intro}

Matrix mutation preserves the Smith normal form of a skew-symmetrizable
integer matrix $B$ and the integral congruence class of the skew form $DB$,
where $D$ is a positive integral diagonal symmetrizer. The entries of $D$
give the coordinate lattice additional structure. At a prime $p$, indices with
the same valuation of the symmetrizer entry carry an alternating form over
$\F_p$. We ask how the forms on different layers interact under mutation.
The distinction already occurs on three layers. Two rank-one maps into the
dual of the middle radical can have the same image line or distinct image
lines. Comparing the maps separately loses this distinction. We show that
matrix mutation preserves their relative position and determine all systems
of pairings that occur for a prescribed symmetrizer.

\subsection{Radical pairings and their classification}

For $D=\diag(d_1,\ldots,d_n)$, write
\begin{equation}
 \BD=\{B\in M_n(\Z):DB=-(DB)\trans\}.
 \label{eq:symmetrizer}
\end{equation}
Mutation preserves $\BD$ by Fomin and Zelevinsky's mutation rule and its
symmetrizer identity~\cite[Definition~4.2 and Proposition~4.5]{FZ}.
We orient a support edge from $i$ to $j$ when $b_{ij}>0$. Mutation
equivalence allows a final simultaneous permutation of rows and columns
as in~\cite[Definition~2.8.1]{FWZ}. This permutation acts on $D$ as well.

Fix a prime $p$. Write $d_i=p^{v_i}u_i$ with $p\nmid u_i$ and put
$I_a=\{i:v_i=a\}$. Call $a$ occupied if $I_a\ne\varnothing$.
For each occupied $a$, let $V_a=\F_p^{I_a}$ and set
\[
 U_a=\diag(u_i\bmod p:i\in I_a),\qquad
 K_a=U_a\overline B_{a,a},\qquad R_a=\ker K_a,
\]
where $\overline B_{b,a}$ is the reduction modulo $p$ of the block with
rows in $I_b$ and columns in $I_a$. The symmetrizer identity makes $K_a$
alternating. For consecutive occupied levels $a<b$, with any numerical gap,
we define
\begin{equation}
 \beta_{a,b}(x,y)=y\trans U_b\overline B_{b,a}x
 \qquad(x\in R_a,\ y\in R_b).
 \label{eq:intro-pairing}
\end{equation}
Let $\LL_p(B,D)$ consist of the spaces $(V_a,K_a)$, labelled by the
integers $a$, and these pairings. A layer isomorphism may change the
basis inside each $V_a$. At $p=2$, each $K_a$ has a unique quadratic refinement $q_a$
taking the value one on every coordinate vector. Write $\LL_2^q(B,D)$ for
the system with these quadratic forms included.

\begin{maintheorem}[Compatible radical pairings]
\label{thm:main-system}
For each mutation $B\mapsto B'$, there are isometries
$T_a:(V'_a,K'_a)\to(V_a,K_a)$ such that, for every pair of consecutive
occupied levels,
\[
 \beta'_{a,b}(x,y)=\beta_{a,b}(T_ax,T_by)
 \qquad(x\in R'_a,\ y\in R'_b).
\]
At $p=2$ the same maps satisfy $q'_a=q_a\circ T_a$. The isomorphism
classes of $\LL_p(B,D)$ and $\LL_2^q(B,D)$ are invariant under mutation
and simultaneous relabelling of $(B,D)$. Taking $D$ primitive on each
connected component makes these invariants intrinsic to $B$.
\end{maintheorem}

In the mutation formula a cross-layer block acquires terms involving the
alternating forms at its endpoints. Restricting to the two radicals kills
these terms. At a shared layer a single isometry then acts on both
pairings. For $p=2$, the changes of basis on the individual layers are instances
of Seven's basic moves for the odd-weight graph~\cite[Proposition~5.2
and Section~5.1]{Seven2007}. For skew-symmetric integer matrices, Seven
and \"Unal record the resulting quadratic invariant in
\cite[Proposition~1.5]{SU}. Theorem~\ref{thm:main-system} exhibits one
family of isometries preserving the layer forms and all incident
pairings for a general skew-symmetrizable matrix.

Order the occupied levels as $a_1<\cdots<a_m$. Assign $R_{a_j}$ to vertex
$j$ for $j$ odd and its dual $R_{a_j}^*$ for $j$ even. Evaluating a pairing
on its odd endpoint gives an arrow to the dual space at its even endpoint.
In this way the pairings define a representation $\RR_p(B,D)$ of
\[
 1\longrightarrow 2\longleftarrow 3\longrightarrow 4\longleftarrow\cdots .
\]
In its interval decomposition, a summand supported on $[s,t]$ has a copy of
$\F_p$ at each vertex from $s$ to $t$, with identity maps on the intervening
arrows. The multiset of these intervals is unique~\cite[Proposition~2.2 and
Theorem~2.5]{CdS}. Together with the ordered valuation labels it forms the
\emph{radical barcode}.

\begin{maintheorem}[Classification and realization]
\label{thm:main-barcode}
Fix $p$ and $D$, and put $n_j=|I_{a_j}|$.
\begin{enumerate}
\item Two matrices in $\BD$ have isomorphic systems of alternating spaces
and radical pairings if and only if their radical barcodes agree.
\item A finite-dimensional representation over $\F_p$ of the displayed
quiver, with dimension $r_j$ at vertex $j$, is isomorphic to $\RR_p(B,D)$
for some $B\in\BD$ if and only if
\[
 0\le r_j\le n_j,\qquad n_j-r_j\equiv0\pmod2
 \qquad(1\le j\le m).
\]
Every such representation can be realized with all entries of $B$ strictly
above the diagonal positive, hence with complete acyclic support.
\end{enumerate}
\end{maintheorem}

The first assertion uses extension of radical isomorphisms to the
alternating layer spaces. In the second, the parity conditions are the
alternating-rank restrictions at the vertices. Independent integral edge
parameters allow the prescribed arrows to be realized simultaneously.
For the quadratic refinement, the additional data are the individual
quadratic types and the linear functionals $q_a|_{R_a}$, recorded on the
radical representation (Proposition~\ref{prop:marked}).

Proposition~\ref{prop:stabilized-pair} illustrates what the classification
detects. Two complete acyclic matrices with the same primitive symmetrizer
have integrally congruent skew forms, the same Smith normal form, and
isomorphic quadratic systems on each adjacent pair of layers. If $L_1$ and $L_3$ denote the arrows into the middle vertex, both have
rank one in each example. What distinguishes them is
\[
 \dim(\operatorname{im}L_1+\operatorname{im}L_3)
 =2-\dim(\operatorname{im}L_1\cap\operatorname{im}L_3).
\]
The two images coincide in the first example and intersect trivially in
the second. Theorem~\ref{thm:main-system} therefore distinguishes their mutation
classes. At every odd prime, Proposition~\ref{prop:odd-sign} gives a pair
with different joint ranks and identical entrywise absolute values.

\subsection{A determinant application at the prime two}

The relative position of two incident pairings distinguishes the preceding
examples. A scalar invariant asks how much of this information can survive
in a single determinant. Casals~\cite{Casals} introduced such a residue for
skew-symmetric matrices. For a skew-symmetrizable matrix, Huang and Ma
\cite[Definition~1.3]{HM} use the symmetric companion $S(B)$ and define
the residue by
\begin{align}
 S(B)_{ii}&=2,\qquad
 S(B)_{ij}=S(B)_{ji}=\sgn(b_{ij})\sqrt{|b_{ij}b_{ji}|}\quad(i<j),
 \label{eq:companion}\\
 \delta(B)&=\det S(B)\pmod4 .
 \label{eq:delta}
\end{align}
Here $\sgn(0)=0$, and $S(B)$ is similar to an integral matrix by
\eqref{eq:integral-determinant}. For singular layers the relevant evaluations occur on radical lines.
A single such line can contribute through its quadratic value, and two
at consecutive integer levels can contribute through their pairing.

\begin{maintheorem}[The pointwise determinant formula]
\label{thm:radical-formula}
Let $p=2$, write $d_i=2^{v_i}u_i$ with $u_i$ odd, and put
$U_D=\prod_i u_i$. For each occupied $a$, let $r_a=\dim R_a$ and set
$\Sigma=\{a:r_a>0\}$. When $r_a=1$, let $z_a$ be the unique nonzero
vector in $R_a$. Then
\begin{equation}
 \delta(B)=
 \begin{cases}
 (-1)^{n/2}U_D, & \Sigma=\varnothing,\\
 2q_a(z_a), & \Sigma=\{a\},\quad r_a=1,\\
 2\beta_{a,a+1}(z_a,z_{a+1}),
     & \Sigma=\{a,a+1\},\quad r_a=r_{a+1}=1,\\
 0, & \text{otherwise}.
 \end{cases}
 \label{eq:radical-formula}
\end{equation}
All four lines are read modulo four. In the middle two lines the value in
$\F_2$ is represented by $0$ or $1$ before multiplication by two.
\end{maintheorem}

\begin{corollary}[Fixed-symmetrizer range]
\label{cor:range}
Let $n\ge2$ and put $O(D)=\{a:|I_a|\text{ is odd}\}$. For fixed $D$,
the range determined by Tang~\cite[Theorem~1.2]{Tang} is given in
$\Z/4\Z$ by
\begin{equation}
 \{\delta(B):B\in\BD\}=
 \begin{cases}
 \{0,(-1)^{n/2}U_D\}, & O(D)=\varnothing,\\
 \{0,2\}, & |O(D)|=1,\\
 \{0,2\}, & O(D)=\{a,a+1\}\text{ for some }a,\\
 \{0\}, & \text{otherwise}.
 \end{cases}
 \label{eq:exact-range}
\end{equation}
Each residue is attained on complete acyclic support. For $n=1$ the
image is $\{2\}$.
\end{corollary}

Theorem~\ref{thm:radical-formula} evaluates $\delta$ at a given $B$.
Taking its image as $B$ varies recovers Tang's range. Positive lifts of
the edge parameters in the matching constructions give the complete
acyclic representatives. The pointwise
formula also explains the role of numerical adjacency. A larger gap
between consecutive occupied levels can support a nonzero pairing,
but the corresponding transpositions contribute zero modulo four.

In even size, once $D$ is fixed, the formula uses only the radical
dimensions, the separate arrow ranks and the valuation labels. Tang's
identity $\delta(B)\equiv(-1)^{n/2}\det B\pmod4$ gives another
description of the same scalar~\cite[Theorem~1.1]{Tang}. In odd size,
a nonzero residue requires exactly one singular layer, whose radical is
a line on which the quadratic restriction is nonzero.
Example~\ref{ex:odd-barcode-loss} gives equal barcodes with different
residues in size three. Conversely, in Proposition~\ref{prop:stabilized-pair}
three layers have odd size, so the residue vanishes for both matrices
even though their joint ranks differ.

\subsection{Relation to other invariants}

When $\gcd_i d_i=1$, the valuations have a lattice interpretation in the
seed formalism of Gross, Hacking and Keel with all indices unfrozen
\cite[Section~2, Remark~2.1]{GHK}. The same lattice calculation applies
to every positive integral $D$. In a basis $e_i$ of $N=\Z^n$, set
\[
 N^\circ=\bigoplus_i\Z d_i e_i,\qquad
 \omega(e_i,e_j)=b_{ij}/d_j,\qquad
 \omega(d_i e_i,d_j e_j)=d_i b_{ij}.
\]
Thus $DB$ is the Gram matrix on $N^\circ$. Inside $N^\circ/pN^\circ$,
the sublattice inclusion gives the flag
\[
 \frac{(N^\circ\cap p^a N)+pN^\circ}{pN^\circ}
 =\operatorname{span}_{\F_p}\{\overline{d_i e_i}:v_i\ge a\}.
\]
Indeed, membership of $\sum_i c_i d_i e_i$ in $p^aN$ requires
$p^{\max(a-v_i,0)}\mid c_i$. Passing from step $a$ to step $a+1$
therefore singles out the indices in $I_a$.
Remark~\ref{rem:filtered-complex} identifies the pairings between
successive occupied layers with connecting maps of a filtered complex.

Other mutation invariants provide comparisons for the examples.
Mutation preserves the gcd of each indexed row and column
\cite[discussion after Theorem~2.8.4]{FWZ}. Liu and Pan give the
column-gcd statement for totally sign-skew-symmetric matrices
\cite[Theorem~1]{LP}. Seven's invariant is the sorted list of gcds of
incident diagram weights. Its proof gives equality at each vertex before
relabelling~\cite[Theorem~1.3 and Section~3.2]{Seven2013}.
For connected acyclic matrices, Liu and Pan~\cite[Theorem~3]{LP} give a
criterion in terms of source and sink mutations up to relabelling.
Such moves preserve the entrywise absolute values. Our examples specify
which integral invariants and which individual layer or edge data can agree
when the relative positions at a common radical differ.

Section~\ref{sec:prelim} gives the integral mutation and divisibility
identities used throughout. Sections~\ref{sec:layers} and~\ref{sec:barcodes}
prove Theorems~\ref{thm:main-system} and~\ref{thm:main-barcode}.
Section~\ref{sec:separation} treats separation at a common layer.
Section~\ref{sec:localization} proves Theorem~\ref{thm:radical-formula}
and derives Corollary~\ref{cor:range}.

\section{Preliminaries}
\label{sec:prelim}

The mutation factorization controls changes of basis on the layers. A
second description, using one integer for each pair of indices, will
control which entries survive reduction modulo a prime.

\subsection{Mutation and primitive symmetrizers}
For $x\in\Z$, let $\ip{x}=\max(x,0)$. Mutation at $k$ sends $B\in\BD$
to $B'=\mu_k(B)$ with
\begin{equation}
 b'_{ij}=
 \begin{cases}
 -b_{ij},& i=k\text{ or }j=k,\\
 b_{ij}+\ip{b_{ik}}\ip{b_{kj}}-\ip{-b_{ik}}\ip{-b_{kj}},&i,j\ne k .
 \end{cases}
 \label{eq:mutation}
\end{equation}
It is an involution of $\BD$~\cite[Exercise~2.7.7]{FWZ}. Define $E=E_k(B)$
and $F=F_k(B)$ by changing only column $k$ and row $k$, respectively, of the
identity matrix. Their new entries are
\[
 E_{kk}=F_{kk}=-1,\qquad E_{ik}=\ip{-b_{ik}},\qquad
 F_{kj}=\ip{b_{kj}}\quad(i,j\ne k).
\]
The mutation factorization~\cite[proof of Theorem~2.8.3]{FWZ} gives
\begin{equation}
 B'=EBF,\qquad DE=F\trans D,\qquad
 DB'=F\trans(DB)F,\qquad \det E=\det F=-1.
 \label{eq:mutation-factorization}
\end{equation}
For $i,j\ne k$ and $x=b_{ik}$, $y=b_{kj}$, the correction in $(EBF)_{ij}$ is
\[
 \ip{-x}y+x\ip{y}
 =\ip{x}\ip{y}-\ip{-x}\ip{-y}.
\]
The $k$th row and column change sign because $b_{kk}=0$. For $i\ne k$,
the symmetrizer relation gives
\[
 (DE)_{ik}=d_i\ip{-b_{ik}}=\ip{-d_ib_{ik}}
 =\ip{d_kb_{ki}}=d_k\ip{b_{ki}}=(F\trans D)_{ik}.
\]
All other entries of $DE=F\trans D$ agree by construction. Multiplying
$B'=EBF$ by $D$ therefore gives the asserted congruence. The factors are
unimodular, each with determinant $-1$, so mutation preserves $\det B$,
its Smith normal form $\SNF(B)$, and the integral congruence class of $DB$.
Here $\SNF(B)$ is the diagonal form under unimodular row and column operations,
with positive entries $s_1\mid\cdots\mid s_r$ followed by zeros. Under
integral congruence a single unimodular $P$ acts by $S\mapsto P\trans SP$.
A simultaneous relabelling by a permutation matrix $P$ takes $(B,D)$ to $(P\trans BP,P\trans DP)$ and acts on
$DB$ by congruence.

The entry ideals of individual rows also survive mutation. Write
$J_i(B)=\sum_j\Z b_{ij}$. For $i\ne k$ and $j\ne k$ the two correction
terms in~\eqref{eq:mutation} are multiples of $b_{ik}$, and
$b'_{ik}=-b_{ik}$. Row $k$ changes sign. Consequently
\[
 J_i(B')\subseteq J_i(B),\qquad
 J_i(B)=J_i(\mu_k(B'))\subseteq J_i(B').
\]
Thus the nonnegative generator of $J_i(B)$, including zero for a zero row,
is invariant. Applying this result to $B\trans$ gives the column gcds,
since transposition commutes with~\eqref{eq:mutation}. Relabelling permutes
the two lists.

To use the entries of the symmetrizer as labels for $B$ itself, fix its
normalization on each connected component. The support graph of $B$ has an edge $\{i,j\}$ when $b_{ij}\ne0$. A
positive integral symmetrizer is \emph{componentwise primitive} if its
entries on each connected component have gcd one.

\begin{lemma}
\label{lem:primitive}
Every skew-symmetrizable integer matrix has a unique componentwise
primitive symmetrizer. Mutation preserves this symmetrizer and the
connected-component partition. Relabelling permutes the symmetrizer
accordingly.
\end{lemma}
\begin{proof}
Along each edge the ratio $d_i/d_j=-b_{ji}/b_{ij}$ is fixed. Hence all
symmetrizers are proportional on each component~\cite[Lemma~2.7.13]{FWZ},
and clearing denominators and dividing out the gcd gives the unique
primitive choice. Equation~\eqref{eq:mutation} creates no edge between
distinct components. The same assertion for the inverse mutation gives
equality of the two component partitions. Equation~\eqref{eq:mutation-factorization}
shows that the same diagonal matrix symmetrizes $B'$, with gcd one on
each of its components. Its behaviour under relabelling
follows from uniqueness.
\end{proof}

For disconnected $B$, one may also retain the multiset of the layer
systems of the individual components to record the component
decomposition. A nonprimitive choice of $D$ illustrates the need to
transport the symmetrizer under relabelling. Take
$J_0=\left(\begin{smallmatrix}0&1\\-1&0\end{smallmatrix}\right)$,
$B=J_0\oplus2J_0$, $B'=2J_0\oplus J_0$ and $D=\diag(1,1,2,2)$.
Interchanging the components takes $B$ to $B'$. At fixed $D$ the entry
gcds of $DB=J_0\oplus4J_0$ and $DB'=2J_0\oplus2J_0$ are $1$ and $2$,
so the two skew forms are integrally incongruent. Their $2$-adic radical
dimensions, in level order, are $(0,2)$ and $(2,0)$. The componentwise
primitive symmetrizer of either matrix is $I_4$.

\subsection{Edge parameters and valuations}
The integral companion $A=A(B)$ of Tang~\cite[Lemma~2.1]{Tang} is given by
\begin{equation}
 A_{ii}=2,\qquad A_{ij}=b_{ij}\ (i<j),\qquad A_{ij}=-b_{ij}\ (i>j).
 \label{eq:integral-companion}
\end{equation}
The identity $d_ib_{ij}=-d_jb_{ji}$ makes $DA$ symmetric and gives
\begin{equation}
 S(B)=D^{1/2}A(B)D^{-1/2},\qquad \det S(B)=\det A(B)\in\Z .
 \label{eq:integral-determinant}
\end{equation}
Indeed, its $(i,j)$ entry for $i<j$ is
$\sqrt{d_i/d_j}\,b_{ij}=\sgn(b_{ij})\sqrt{|b_{ij}b_{ji}|}$.
The identities hold on every principal submatrix in the inherited index
order. We keep this order when forming $A(B)$, even if its rows and
columns are subsequently grouped by valuation.

To describe $\BD$ integrally, for $i<j$ put
$g_{ij}=\gcd(d_i,d_j)$. Since $d_i/g_{ij}$ and $d_j/g_{ij}$ are coprime,
the matrices in $\BD$ are parametrized by independent integers $t_{ij}$ via
\begin{equation}
 b_{ij}=\frac{d_j}{g_{ij}}t_{ij},\qquad
 b_{ji}=-\frac{d_i}{g_{ij}}t_{ij},\qquad
 (DB)_{ij}=\lcm(d_i,d_j)t_{ij}.
 \label{eq:parameters}
\end{equation}
Conversely, any choice of the $t_{ij}$ gives an element of $\BD$.
These integers are the upper-triangular entries of the signed
multiplicity matrix in~\cite[(2.1) and Lemma~2.3]{LZ}, whose quiver uses
the opposite arrow convention. Tang uses the same parameters
in~\cite[(6)]{Tang}. Write $t_{\{i,j\}}=t_{\min(i,j),\max(i,j)}$.
The following estimates extend the directed divisibility used for
$p=2$ in~\cite[(8)]{Tang}.

\begin{lemma}
\label{lem:cycle-valuation}
Let $v_i=v_p(d_i)$ for a prime $p$. On each support edge,
\begin{align}
 v_p(b_{ij})&=\max(v_j-v_i,0)+v_p(t_{\{i,j\}}),
 \label{eq:edge-valuation}\\
 v_p(A_{ij}A_{ji})&=|v_i-v_j|+2v_p(t_{\{i,j\}}).
 \label{eq:transposition-valuation}
\end{align}
For a simple support cycle $i_1,\ldots,i_\ell,i_{\ell+1}=i_1$ of length
$\ell\ge3$,
\begin{equation}
 v_p\!\left(\prod_{s=1}^{\ell}A_{i_s i_{s+1}}\right)
 =\frac12\sum_{s=1}^{\ell}|v_{i_s}-v_{i_{s+1}}|
  +\sum_{s=1}^{\ell}v_p(t_{\{i_s,i_{s+1}\}}).
 \label{eq:cycle-valuation}
\end{equation}
In particular, every cycle product meeting two valuation levels is
divisible by $p$.
\end{lemma}
\begin{proof}
In~\eqref{eq:parameters}, $v_p(g_{ij})=\min(v_i,v_j)$, so the
valuation of the factor multiplying $t_{\{i,j\}}$ in $\lvert b_{ij}\rvert$
is $v_j-\min(v_i,v_j)$. Adding the two directed valuations gives
\eqref{eq:transposition-valuation}, since
$\ip{v_j-v_i}+\ip{v_i-v_j}=|v_i-v_j|$. For a longer cycle put
$h_s=v_{i_{s+1}}-v_{i_s}$. Then
\[
 \sum_s h_s=0,\qquad
 \sum_s\ip{h_s}=\tfrac12\sum_s(|h_s|+h_s)=\tfrac12\sum_s|h_s|.
\]
The off-diagonal entries of $A$ agree with those of $B$ up to sign, so
summing~\eqref{eq:edge-valuation} gives~\eqref{eq:cycle-valuation}.
If the cycle visits different levels, at least one $h_s$ is positive.
Products with a zero factor are divisible by $p$ as well.
\end{proof}

\section{Compatible valuation-layer systems}
\label{sec:layers}

The directed divisibility in Lemma~\ref{lem:cycle-valuation} makes the
reduction of $B$ block lower triangular. Its diagonal blocks, after
multiplication by the units from $D$, are alternating. Recall that an
alternating bilinear form $K$ satisfies $K(x,x)=0$ for every $x$. Its
radical is $\{x:K(x,y)=0\text{ for all }y\}$, an intrinsic subspace
even when the form is degenerate. It is on these subspaces that the
blocks immediately below the diagonal define invariant pairings.

\subsection{The layer forms and their covariance}
Fix a prime $p$ and put
\begin{equation}
 d_i=p^{v_i}u_i,\quad p\nmid u_i,\qquad I_a=\{i:v_i=a\},\qquad
 V_a=\F_p^{I_a},\qquad U_a=\diag(u_i\bmod p:i\in I_a).
 \label{eq:p-layers}
\end{equation}
A bar denotes reduction modulo $p$. We order blocks by increasing occupied
level and keep the original index order within each block. Subscripts
$b,a$ denote rows in $I_b$ and columns in $I_a$. The diagonal blocks
\begin{equation}
 K_a=U_a\overline B_{a,a},\qquad R_a=\rad K_a=\ker K_a
 \label{eq:alternating-layer}
\end{equation}
give alternating forms $K_a(x,y)=x\trans K_a y$, since $b_{ii}=0$ and
$u_i b_{ij}=-u_j b_{ji}$ for $i,j\in I_a$.
For consecutive occupied levels $a<b$, of any numerical distance, set
\begin{equation}
 C_{b,a}=U_b\overline B_{b,a},\qquad
 \beta_{a,b}(x,y)=y\trans C_{b,a}x\quad(x\in R_a,\ y\in R_b).
 \label{eq:radical-pairings}
\end{equation}
At $p=2$ we have $U_a=I_{|I_a|}$. The quadratic refinement of $K_a$
taking value one on each coordinate vector is
\begin{equation}
 q_a(x)=\sum_{i\in I_a}x_i+
 \sum_{\substack{i<j\\i,j\in I_a}}(b_{ij}\bmod2)x_ix_j .
 \label{eq:quadratic-layers}
\end{equation}
Indeed, $q_a(x+y)+q_a(x)+q_a(y)=x\trans K_a y$. Any two refinements
with this polar form differ by a linear functional over $\F_2$, and that
functional vanishes if it vanishes on the coordinate basis.

\begin{definition}
\label{def:layer-system}
The system $\LL_p(B,D)$ consists of the occupied integer labels, the
alternating spaces $(V_a,K_a)$ and the pairings $\beta_{a,b}$. An
isomorphism between two systems with the same labels is a family of
linear isomorphisms $T_a:V'_a\to V_a$ such that
\begin{align}
 K'_a(x,x')&=K_a(T_ax,T_ax'),\label{eq:system-alternating}\\
 \beta'_{a,b}(x,y)&=\beta_{a,b}(T_ax,T_by)
   \quad(x\in R'_a,\ y\in R'_b).\label{eq:system-pairing}
\end{align}
Systems with different labels are nonisomorphic. The decorated system
$\LL_2^q(B,D)$ includes the forms~\eqref{eq:quadratic-layers} and
requires
\begin{equation}
 q'_a=q_a\circ T_a.
 \label{eq:system-quadratic}
\end{equation}
\end{definition}

For a mutation $B'=\mu_k(B)$, use its factors $E,F$
from~\eqref{eq:mutation-factorization} and set
\begin{equation}
 T_a=\overline F_{a,a}.
 \label{eq:layer-isomorphisms}
\end{equation}
Write $U=\bigoplus_aU_a$, $M=U\overline B$, $G=U\overline E U^{-1}$
and $M'=U\overline{B'}$. The equality $M'=GM\overline F$ controls the
diagonal blocks and their first subdiagonal simultaneously.

\begin{lemma}
\label{lem:layer-covariance}
Each $T_a$ is invertible, and
\begin{equation}
 K'_a=T_a\trans K_aT_a.
 \label{eq:layer-covariance}
\end{equation}
If $k\notin I_a$, then $T_a=I$.
\end{lemma}
\begin{proof}
If $i\in I_a$, $j\in I_b$ and $a<b$, then $p^{b-a}\mid b_{ij}$
by~\eqref{eq:edge-valuation}, also when $b_{ij}=0$. The same divisibility
holds for the off-diagonal entries $E_{ij},F_{ij}$, each of which is zero
or a positive part of $\pm b_{ij}$. Hence $M,G,\overline F$ are block
lower triangular. Put $D_a^{\rm u}=\diag(u_i:i\in I_a)$ over $\Z$.
Restricting $DE=F\trans D$ to level $a$ and dividing by $p^a$ gives
\[
 D_a^{\rm u} E_{a,a}=F_{a,a}\trans D_a^{\rm u},\qquad
 G_{a,a}=U_a\overline E_{a,a}U_a^{-1}=T_a\trans .
\]
The diagonal block of $M'=GM\overline F$ is therefore
$K'_a=T_a\trans K_aT_a$. Finally $F_{a,a}$ is the identity if $k\notin
I_a$. Otherwise only row $k$ differs from the identity, and its diagonal
entry is $-1$, so $\det F_{a,a}=-1$. In particular
\[
 R'_a=T_a^{-1}(R_a).
\]
\end{proof}

The block immediately below the diagonal acquires one correction from
each endpoint. Restricting the two arguments to the respective radicals
eliminates both corrections.

\begin{lemma}
\label{lem:pairing-covariance}
For consecutive occupied levels $a<b$,
\begin{equation}
 y\trans C'_{b,a}x=(T_by)\trans C_{b,a}(T_ax)
 \quad(x\in R'_a,\ y\in R'_b).
 \label{eq:pairing-covariance}
\end{equation}
\end{lemma}
\begin{proof}
There are no blocks between $a$ and $b$. On taking the $(b,a)$ block
of $M'=GM\overline F$ one obtains
\[
 C'_{b,a}=G_{b,a}K_aT_a+T_b\trans C_{b,a}T_a+
                  T_b\trans K_b\overline F_{b,a}.
\]
In particular the two endpoint mutations give, respectively,
\begin{align}
 C'_{b,a}&=(C_{b,a}+G_{b,a}K_a)T_a &&(k\in I_a),
 \label{eq:lower-correction}\\
 C'_{b,a}&=T_b\trans(C_{b,a}+K_b\overline F_{b,a}) &&(k\in I_b).
 \label{eq:upper-correction}
\end{align}
Here $F_{b,a}=0$ if $k\notin I_b$ and $G_{b,a}=0$ if $k\notin I_a$,
by the single-row and single-column definitions. In particular, a mutation
at any other level leaves $C_{b,a}$ unchanged. For $x\in R'_a$ and
$y\in R'_b$ the two terms that could correct the pairing satisfy
\[
 y\trans G_{b,a}K_aT_ax=0,\qquad
 (T_by)\trans K_b\overline F_{b,a}x=0,
\]
because $T_ax\in R_a$, $T_by\in R_b$, and $K_b\trans=-K_b$.
The middle term is~\eqref{eq:pairing-covariance}.
\end{proof}

\begin{proof}[\textbf{Proof of Theorem~\ref{thm:main-system}}]
Lemmas~\ref{lem:layer-covariance} and~\ref{lem:pairing-covariance}
give~\eqref{eq:system-alternating} and~\eqref{eq:system-pairing}, with
the same $T_a$ in every pairing incident to $a$. At $p=2$ the polar
forms of $q'_a$ and $q_a\circ T_a$ agree, so it suffices to check
their values on coordinate vectors. If $k\notin I_a$, then $T_a=I$.
For $k\in I_a$, the map $T_a$ fixes $e_k$ and sends $e_i$ to
$e_i+c_i e_k$ for $i\ne k$, where $c_i=\ip{b_{ki}}\bmod2$.
If $c_i=1$, then $b_{ki}$ is odd. At this level $u_i$ and $u_k$ are
odd, so $b_{ik}\equiv b_{ki}\pmod2$ and $K_a(e_i,e_k)=1$. Hence
\[
 q_a(e_i+c_i e_k)=
 \begin{cases}
 q_a(e_i)=1,&c_i=0,\\
 q_a(e_i)+q_a(e_k)+K_a(e_i,e_k)=1,&c_i=1.
 \end{cases}
\]
Thus $q'_a$ and $q_a\circ T_a$ agree on the coordinate basis, proving
\eqref{eq:system-quadratic}. These transformations on a layer are the
basic moves on its odd-weight graph described
in~\cite[Proposition~5.2 and Section~5.1]{Seven2007}. Seven and \"Unal state the corresponding invariance for skew-symmetric
integer matrices in~\cite[Proposition~1.5]{SU}.

Simultaneous relabelling reindexes the forms and pairings. Within a
binary layer $b_{ij}\equiv b_{ji}\pmod2$, so reordering its indices
also preserves~\eqref{eq:quadratic-layers}. Lemma~\ref{lem:primitive}
gives the intrinsic system for the componentwise primitive choice of $D$.
\end{proof}

\begin{remark}[The filtered complex]
\label{rem:filtered-complex}
Place the two copies of $V=\bigoplus_a V_a$ in the complex
$V\xrightarrow{M}V$ in degrees zero and one. For the occupied levels
$a_1<\cdots<a_m$ use the decreasing filtration
$F^jV=\bigoplus_{i\ge j}V_{a_i}$ on both copies. At position $j$ the
graded differential is $K_{a_j}$. For $a=a_j$, $b=a_{j+1}$ the
differential modulo $F^{j+2}$ on $F^j$ has matrix
\[
 \begin{pmatrix}K_a&0\\ C_{b,a}&K_b\end{pmatrix}.
\]
For any $x\in\ker K_a$, every lift $(x,w)$ has image
$(0,C_{b,a}x+K_bw)$. Passing to the cokernel makes the second entry
independent of $w$. This is the connecting homomorphism for the
two-step filtration quotient, hence the first spectral-sequence
differential~\cite[Lemma~12.24.3(1)]{Stacks}
\[
 d_1^{j,-j}\colon E_1^{j,-j}=\ker K_a
    \longrightarrow E_1^{j+1,-j}=\operatorname{coker}K_b,
 \qquad x\longmapsto[C_{b,a}x].
\]
In the coordinate pairing, $y\trans K_bv=0$ for every $y\in R_b$ and
$v\in V_b$. The annihilator of $R_b$ has dimension
$\dim V_b-\dim R_b=\rank K_b$, so it equals $\operatorname{im}K_b$.
Consequently $[z]\mapsto(y\mapsto y\trans z)$ identifies
$\operatorname{coker}K_b$ with $R_b^*$. Under this identification,
$d_1^{j,-j}(x)(y)=\beta_{a,b}(x,y)$. Moreover
\[
 G^{-1}M'=M\overline F.
\]
Both $\overline F$ and $G^{-1}$ are invertible block lower triangular
matrices. They define a filtered chain isomorphism from the primed to
the unprimed complex, inducing isomorphisms on all
pages~\cite[Lemma~12.24.4]{Stacks}.
At level $a$ the maps on the graded source and target are $T_a$ and
$T_a^{-\mathsf T}$. On the kernel and cokernel they induce
$f_a=T_a|_{R'_a}$ and $(f_a^*)^{-1}$, respectively. This accounts for
the compatibility of the two incident pairings at an interior level.
\end{remark}

\subsection{Quadratic types and adjacency}
At $p=2$, write
\begin{equation}
 \QQ_D(B)=\bigl([q_a]\bigr)_{a:I_a\ne\varnothing}
 \label{eq:quadratic-profile}
\end{equation}
for the profile of individual quadratic isometry classes, indexed by
their integer valuation labels.

\begin{corollary}
\label{cor:profile}
The profile $\QQ_D(B)$ is invariant under mutation of $(B,D)$ and
simultaneous relabelling. The componentwise primitive choice makes it
intrinsic to $B$.
\end{corollary}
\begin{proof}
Omit the pairings in Theorem~\ref{thm:main-system}.
\end{proof}

For a binary quadratic space $(V,q)$ let $R$ be its polar radical and
$\lambda=q|_R$. We have $q(v+r)=q(v)+\lambda(r)$ for $r\in R$. Thus, if
$\lambda=0$, the formula $\bar q(v+R)=q(v)$ defines a quadratic form on
$V/R$ with nonsingular polar form. Any complement $H$ of $R$ identifies
$(V,q)$ with the orthogonal sum of $(V/R,\bar q)$ and $(R,0)$.
Its isometry type is determined by $\dim V$, $\dim R$, and the Arf
invariant of $\bar q$~\cite[Section~1]{SU}. On a symplectic basis $e_1,f_1,\ldots,e_s,f_s$ our convention is
\[
 \Arf(q)=\sum_{i=1}^s q(e_i)q(f_i)\in\F_2
\]
for a nonsingular $q$, with value zero in dimension zero. To see the
classification in these terms, the sum
\[
 \sum_{v\in V}(-1)^{q(v)}
 =\prod_{i=1}^s\!
   \sum_{x,y\in\F_2}(-1)^{xq(e_i)+yq(f_i)+xy}
 =2^s(-1)^{\Arf(q)}
\]
is intrinsic when $q$ is nonsingular. A nonsingular plane containing a nonzero
isotropic vector $e$ has a symplectic basis with $q(e)=q(f)=0$,
by replacing $f$ by $f+q(f)e$. This is a hyperbolic plane. In dimension
at least four an isotropic vector always exists. Indeed, if the first two
symplectic planes are both anisotropic, then $q(e_1+e_2)=1+1=0$.
Splitting off hyperbolic planes leaves either zero or one anisotropic
plane. The displayed sign distinguishes the two normal forms.

If $\lambda\ne0$, a single isometry type occurs at fixed ambient and
radical dimensions. To see this, compare $V=R\oplus H$ and
$V'=R'\oplus H'$ with nonzero restrictions $\lambda,\lambda'$.
Choose an isomorphism $f:R'\to R$ with $\lambda f=\lambda'$, a symplectic
isomorphism $T:H'\to H$ of the polar spaces and $r_0\in R$ with
$\lambda(r_0)=1$. The function $\ell(h)=q'(h)+q(Th)$ is linear
on $H'$, since its polar form vanishes. The map
\[
 r'+h\longmapsto f(r')+Th+\ell(h)r_0
\]
is an isomorphism, since its diagonal blocks $f,T$ are invertible.
The image has quadratic value
$\lambda'(r')+q(Th)+\ell(h)=q'(r'+h)$. This includes $H=0$.

\begin{example}
\label{ex:nonconsecutive}
For $p=2$ take
\[
 D=\diag(1,2,4),\qquad
 B=\begin{pmatrix}0&2&4\\-1&0&2\\-1&-1&0\end{pmatrix}.
\]
Each layer is a one-dimensional radical. For the two outer layers the
direct block has scalar $b_{31}\bmod2=1$. Since $b_{32}=b_{21}=-1$,
mutation at vertex $2$ gives
\[
 b'_{31}=b_{31}+\ip{b_{32}}\ip{b_{21}}
             -\ip{-b_{32}}\ip{-b_{21}}=-1-1=-2.
\]
Thus the direct block between the outer layers becomes zero modulo two.
The adjacent entries $b_{21},b_{32}$ change sign and remain odd, and
both outer layer maps are the identity. An intervening occupied level can thus
change the direct pairing of the endpoint radicals.
\end{example}

With a single occupied level the undecorated system is an alternating
space, classified by dimension and rank. At $p=2$ the decoration also
records its quadratic isometry type. In particular, a connected
skew-symmetric matrix has primitive symmetrizer $I_n$ and one layer
at each prime. A nonzero cross-layer pairing requires nonzero radicals
on two consecutive occupied levels.

\section{Classification and realization of the layer systems}
\label{sec:barcodes}

At a level incident to two pairings, both change by the same radical
isomorphism. A representation of a path records this common change of
basis by assigning one vector space to each vertex and one linear map
to each oriented edge. We first describe the representation and its interval decomposition,
then determine which representations occur for a given $D$.

\subsection{The radical representation}

Fix a prime $p$ and list the occupied levels as $a_1<\cdots<a_m$.
Orient the edges of the path with $m$ vertices from the odd vertices
to the even vertices,
\begin{equation}
 1\longrightarrow 2\longleftarrow 3\longrightarrow 4\longleftarrow\cdots.
 \label{eq:type-A}
\end{equation}
For brevity put $R_j=R_{a_j}$ in this section. The vertex spaces are
\begin{equation}
 W_j=
 \begin{cases}
 R_j,&j\text{ odd},\\
 R_j^*,&j\text{ even}.
 \end{cases}
 \label{eq:quiver-spaces}
\end{equation}
For the edge between $j$ and $j+1$, let $L$ denote the map from its
odd source to its even target. Its evaluation is prescribed by
\[
 \begin{aligned}
 (Lx)(y)&=\beta_{a_j,a_{j+1}}(x,y)
      &&(j\text{ odd},\ x\in R_j,\ y\in R_{j+1}),\\
 (Ly)(x)&=\beta_{a_j,a_{j+1}}(x,y)
      &&(j\text{ even},\ x\in R_j,\ y\in R_{j+1}).
 \end{aligned}
\]
These spaces and arrows form the representation $\RR_p(B,D)$.

For $1\le s\le t\le m$, the interval representation $I[s,t]$ has
space $\F_p$ at vertices $s,\ldots,t$, zero at the other vertices,
and the identity on every arrow with both endpoints in $[s,t]$.
The type-$A$ decomposition theorem gives
\begin{equation}
 \RR_p(B,D)\simeq\bigoplus_{1\le s\le t\le m}I[s,t]^{\oplus\nu_{s,t}} .
 \label{eq:interval-decomposition}
\end{equation}
The interval summands exist by~\cite[Theorem~2.5]{CdS}, and their
multiplicities are unique by~\cite[Proposition~2.2]{CdS}. In particular,
if $\rho_j$ denotes the rank of the arrow between $j$ and $j+1$, then
\begin{equation}
 r_{a_j}:=\dim R_{a_j}=\sum_{s\le j\le t}\nu_{s,t},
 \qquad
 \rho_j=\sum_{s\le j<j+1\le t}\nu_{s,t}.
 \label{eq:barcode-dimensions-ranks}
\end{equation}
Indeed, each summand contributes one precisely when it contains the
vertex or the whole edge in question.

\begin{definition}
\label{def:barcode}
The \emph{radical barcode} $\Barcode_p(B,D)$ consists of the multiset of
intervals in~\eqref{eq:interval-decomposition} and the ordered list of
occupied valuation labels $(a_1,\ldots,a_m)$.
\end{definition}

\begin{theorem}
\label{thm:barcode}
The radical barcode is invariant under mutation and simultaneous relabelling
of $(B,D)$. For the componentwise primitive symmetrizer it is an invariant
of $B$.
\end{theorem}
\begin{proof}
Let $f_j:R'_j\to R_j$ be the radical restrictions of a layer-system
isomorphism. Write $o,e$ for the odd and even endpoints of an edge, and
let $L:R_o\to R_e^*$ and $L':R'_o\to (R'_e)^*$ be its arrows.
For $x\in R'_o$ and $y\in R'_e$, preservation of the pairing gives
$(L'x)(y)=(L f_o x)(f_e y)$. Thus
\begin{equation}
 L'=f_e^* L f_o .
 \label{eq:radical-arrow-transport}
\end{equation}
The vertex maps from the primed to the unprimed representation are
$S_o=f_o$ and $S_e=(f_e^*)^{-1}$. They satisfy $S_eL'=LS_o$
on every edge, including both edges at each interior vertex.
Theorem~\ref{thm:main-system} gives such an isomorphism under mutation
and simultaneous relabelling, with the same valuation labels. Uniqueness
of the multiplicities in~\eqref{eq:interval-decomposition} proves
invariance. Lemma~\ref{lem:primitive} gives the assertion for the
componentwise primitive symmetrizer.
\end{proof}

\subsection{Classification at a fixed symmetrizer}

The representation retains only the radicals. To recover an alternating
layer up to isometry, we also need its ambient dimension, which is fixed
by $D$.

\begin{proof}[\textbf{Proof of Theorem~\ref{thm:main-barcode}\textup{(i)}}]
The preceding proof shows that isomorphic layer systems have equal
barcodes. Conversely, equality of barcodes and~\eqref{eq:interval-decomposition}
give a representation isomorphism $S_j:W'_j\to W_j$. At odd vertices
take $f_j=S_j$. At even vertices $S_j^{-1}:R_j^*\to(R'_j)^*$ is the
dual of a unique isomorphism $f_j:R'_j\to R_j$, characterized by
\[
 \eta(f_jx)=(S_j^{-1}\eta)(x)
 \qquad(\eta\in R_j^*,\ x\in R'_j).
\]
For each arrow the identity $S_eL'=LS_o$ is
\eqref{eq:radical-arrow-transport}. Evaluating it gives
\[
 \beta'_{a_j,a_{j+1}}(x,y)
 =\beta_{a_j,a_{j+1}}(f_jx,f_{j+1}y)
 \qquad(x\in R'_j,\ y\in R'_{j+1}).
\]

Choose complements $V_{a_j}=R_j\oplus H_j$ and
$V'_{a_j}=R'_j\oplus H'_j$. Since $R_j$ pairs to zero with all of
$V_{a_j}$, a vector in $H_j$ orthogonal to $H_j$ lies in
$H_j\cap R_j=0$. Thus the restrictions to $H_j$ and, by the same
argument, to $H'_j$ are nondegenerate alternating forms. Moreover,
\[
 \dim H'_j=n_j-\dim R'_j=n_j-\dim R_j=\dim H_j.
\]
Choose symplectic bases and let $P_j:H'_j\to H_j$ match the
corresponding basis vectors. This also defines the unique map when both
complements are zero. For $r,s\in R'_j$ and $h,k\in H'_j$, we then have
\[
 K_{a_j}(f_jr+P_jh,f_js+P_jk)=K_{a_j}(P_jh,P_jk)
 =K'_{a_j}(h,k)=K'_{a_j}(r+h,s+k).
\]
Hence $f_j\oplus P_j$ is a layer isometry. Its action on either incident
pairing is prescribed by $f_j$, giving an isomorphism of the entire system.
\end{proof}

When $D$ varies, the same proof applies if the ambient layer dimensions
are recorded along with the barcode. For fixed $D$, equality of barcodes
can still hold in different mutation classes. For example, let $n\ge2$
and choose $t_{ih}=p$ for all $i<h$ in~\eqref{eq:parameters}. Both $B$
and $2B$ vanish modulo $p$ and hence have equal barcodes. The positive
gcd of all entries doubles under $B\mapsto2B$, whereas unimodular row
and column operations in~\eqref{eq:mutation-factorization}, as well as
relabelling, preserve this gcd.

\subsection{Realization with a prescribed symmetrizer}

We now prescribe the diagonal forms and the adjacent pairings in layer
coordinates. Each independent entry to be prescribed uses one integer
edge parameter.

\begin{proof}[\textbf{Proof of Theorem~\ref{thm:main-barcode}\textup{(ii)}}]
Let $W$ be a representation of~\eqref{eq:type-A} over $\F_p$. Put
$r_j=\dim W_j$ and $n_j=|I_{a_j}|$. If $W\simeq\RR_p(B,D)$,
rank--nullity gives $n_j-r_j=\rank K_{a_j}$, which is even because
$K_{a_j}$ is alternating. This proves the necessity of
\begin{equation}
 0\le r_j\le n_j,\qquad n_j-r_j\equiv0\pmod2
 \qquad(1\le j\le m).
 \label{eq:fixed-realization-conditions}
\end{equation}

Conversely, assume~\eqref{eq:fixed-realization-conditions}. In
$V_{a_j}=\F_p^{I_{a_j}}$ take a coordinate subspace $R_j$ of dimension
$r_j$ and its coordinate complement $H_j$. Prescribe the layer form
in this decomposition by
\[
 K_j=0_{r_j}\oplus J^{\oplus(n_j-r_j)/2},\qquad
 J=\begin{pmatrix}0&1\\-1&0\end{pmatrix}.
\]
Then $\ker K_j=R_j$. Identify $R_o=W_o$ at odd vertices and $R_e=W_e^*$
at even vertices. For an arrow $L:W_o\to W_e$ the evaluation
$y(Lx)$, for $x\in R_o$ and $y\in R_e$, gives its desired pairing.
Order the arguments by increasing layer and extend by zero on each
complement. The extension has a unique matrix $C_{j+1,j}$ with rows
in $I_{a_{j+1}}$ and columns in $I_{a_j}$. The associated quiver map
recovers $L$ under $W_e\cong W_e^{**}$.

It remains to realize these prescriptions by the same integral matrix.
For $i\ne h$ let
\[
 g_{ih}=p^{\min(v_i,v_h)}\gcd(u_i,u_h),\qquad
 c_{ih}=\frac{u_iu_h}{\gcd(u_i,u_h)} .
\]
Here $g_{ih}=\gcd(d_i,d_h)$ and $p\nmid c_{ih}$. If $i<h$ have the same
valuation, then $u_i b_{ih}=c_{ih}t_{ih}$ and $u_h b_{hi}=-c_{ih}t_{ih}$.
If $i$ is in the lower level and $h$ in the upper level of a consecutive
occupied pair, equation~\eqref{eq:parameters} gives
\[
 u_h b_{hi}=
 \begin{cases}
 -c_{ih}t_{ih}, & i<h,\\
  c_{ih}t_{hi}, & h<i .
 \end{cases}
\]
Thus specifying an upper entry $k$ of $K_j$ amounts to setting
$t_{ih}\equiv c_{ih}^{-1}k\pmod p$. Specifying an entry $c$ of
$C_{j+1,j}$ amounts to setting
$t_{\{i,h\}}\equiv\sgn(i-h)c_{ih}^{-1}c\pmod p$.
Distinct entries in these prescriptions use distinct unordered edges.
Give all unused parameters residue zero. Each prescribed residue has a
positive integral representative, with $p$ available for residue zero.
The resulting $B$ has the given $K_j$ and $C_{j+1,j}$ and realizes $W$.
All $b_{ih}$ with $i<h$ are positive by~\eqref{eq:parameters}, so the
support is complete and every arrow points from a smaller to a larger index.
\end{proof}

\begin{corollary}
\label{thm:realization}
For prescribed levels $0\le a_1<\cdots<a_m$, every finite-dimensional
representation $W$ over $\F_p$ of~\eqref{eq:type-A} is realizable as
\begin{equation}
 \RR_p(B,D)\cong W
 \label{eq:realization}
\end{equation}
on complete acyclic support. One may take $r_j+2$ copies of $p^{a_j}$ on
the diagonal of $D$ at level $a_j$, where $r_j=\dim W_j$.
\end{corollary}
\begin{proof}
Take $n_j=r_j+2$. Every level is then occupied, including those with
$r_j=0$, and $n_j-r_j=2$. Apply Theorem~\ref{thm:main-barcode}\textup{(ii)}.
\end{proof}

For this choice of $D$ the connected support has symmetrizer entries with
gcd $p^{a_1}$. Dividing $D$ by this gcd subtracts $a_1$ from every
valuation and leaves all $u_i$ equal to one. Thus the primitive
normalization translates the labels and preserves the interval multiplicities.

\subsection{Quadratic restrictions on the radical representation}

At $p=2$ put $\lambda_j=q_{a_j}|_{R_j}$. For $r,s\in R_j$,
$\lambda_j(r+s)=\lambda_j(r)+\lambda_j(s)$ because
$K_{a_j}(r,s)=0$. Thus $\lambda_j$ is linear. At an odd vertex it is a
covector on $W_j=R_j$, and at an even vertex it is a vector of
$W_j=R_j^*$. The placement of these functionals relative to the arrows
determines which radical isomorphisms can preserve the quadratic forms.

\begin{proposition}
\label{prop:marked}
For fixed $D$, two decorated systems are isomorphic if and only if their
quadratic spaces at each labelled level are isometric and their radical
representations admit an isomorphism $S_j:W'_j\to W_j$ satisfying
\[
 \lambda_o S_o=\lambda'_o\quad(o\text{ odd}),\qquad
 S_e\lambda'_e=\lambda_e\quad(e\text{ even}).
\]
\end{proposition}
\begin{proof}
A decorated isomorphism gives radical maps $f_j:R'_j\to R_j$
satisfying $f_j^*\lambda_j=\lambda'_j$. The maps $S_o=f_o$ and
$S_e=(f_e^*)^{-1}$ therefore preserve the indicated marks, and
\eqref{eq:radical-arrow-transport} proves that they intertwine the arrows.

Conversely, recover $f_j$ from the marked representation isomorphism as
in the proof of Theorem~\ref{thm:main-barcode}\textup{(i)}. At both
parities $\lambda_j f_j=\lambda'_j$. Choose a quadratic isometry
$P_j:V'_{a_j}\to V_{a_j}$, which exists by the hypothesis on the
individual spaces. It preserves polar forms, so $P_j(R'_j)=R_j$.
The discrepancy on the radical is
\[
 g_j=f_j(P_j|_{R'_j})^{-1}:R_j\to R_j,
 \qquad \lambda_j g_j=\lambda'_j(P_j|_{R'_j})^{-1}=\lambda_j .
\]
For any complement $V_{a_j}=R_j\oplus H_j$ and $r\in R_j$, $h\in H_j$,
one has
\[
 q_{a_j}(g_jr+h)=\lambda_j(g_jr)+q_{a_j}(h)
                 =\lambda_j(r)+q_{a_j}(h)=q_{a_j}(r+h).
\]
Thus $(g_j\oplus 1_{H_j})P_j$ is a quadratic isometry extending $f_j$.
The extensions preserve every pairing by~\eqref{eq:radical-arrow-transport}.
\end{proof}

Even a single arrow can distinguish two placements of a radical
functional, as the following pair shows.

\begin{example}
\label{ex:missing-mark}
For $D=\diag(1,1,2)$ consider
\[
 G_t=\begin{pmatrix}0&2&2\\-2&0&2t\\-1&-t&0\end{pmatrix},
 \qquad t=1,2 .
\]
The matrix $DG_t$ is skew-symmetric. Both layer polar forms vanish,
so the layer spaces are their own radicals, with
$q_0(x)=x_1+x_2$ and $q_1(y)=y$. For the unique nonzero upper
radical vector $1$, the lower row of $G_t$ gives
\[
 \beta_{0,1}(x,1)=x_1+(t\bmod2)x_2.
\]
In both cases the arrow $\F_2^2\to\F_2$ has rank one. A basis vector
of the kernel gives $I[1,1]$, and a complementary vector mapping to
$1$ gives $I[1,2]$. The barcode and the two individual quadratic types
therefore agree. For $t=1$ the displayed functional equals
$q_0$ on the entire lower radical, while for $t=2$ their values on
$(0,1)$ differ.
A decorated isomorphism fixes the nonzero upper vector and pulls back
both lower functionals by the same map, so it preserves their equality.
The two decorated systems are consequently nonisomorphic.
\end{example}

\section{Separation by common-endpoint pairings}
\label{sec:separation}

For three occupied layers, write the radical representation as
$W_1\xrightarrow{L} W_2\xleftarrow{N}W_3$. Its \emph{joint rank}
is $j=\dim(\operatorname{im}L+\operatorname{im}N)$. A common change of
basis at $W_2$ preserves the intersection of the two images. Its dimension
is the multiplicity of the interval meeting both endpoints,
\[
 \nu_{1,3}=\dim(\operatorname{im}L\cap\operatorname{im}N)
          =\rank L+\rank N-j.
\]
Indeed, each copy of $I[1,3]$ contributes one common image line, and
every other interval contributes zero to the intersection.
At each prime, five is the least matrix size for which the joint rank
can vary while the symmetrizer, separate ranks and integral congruence
class of the skew form are fixed. A seven-vertex construction also
fixes the labelled row gcds and the quadratic isometry type of each
adjacent pair of layers.

\subsection{The joint rank at the middle layer}

For $t\in\{1,2\}$ put
\begin{equation}
 B_t=\begin{pmatrix}
 0&2&2&2t&4\\
 -1&0&2&2&2\\
 -1&-2&0&2&2\\
 -t&-2&-2&0&2\\
 -1&-1&-1&-1&0
 \end{pmatrix},\qquad D=\diag(1,2,2,2,4).
 \label{eq:five-vertex-pair}
\end{equation}
The support is complete, the natural order is acyclic, and $D$ is the
primitive symmetrizer in both cases.

\begin{proposition}
\label{prop:cross-pair}
The two matrices in~\eqref{eq:five-vertex-pair} have joint ranks one and
two at their middle $2$-adic layer, respectively. They are mutation
inequivalent. Their individual quadratic layers and separate arrow ranks
agree, as do their column gcds and incident-weight gcds. Moreover,
\begin{align}
 \delta(B_1)&=\delta(B_2)=0,\label{eq:five-delta}\\
 \SNF(B_1)&=\SNF(B_2)=\diag(1,1,2,2,0),\label{eq:five-snfB}\\
 \SNF(DB_1)&=\SNF(DB_2)=\diag(2,2,4,4,0),\label{eq:five-snfDB}
\end{align}
and $DB_1$ and $DB_2$ are congruent over $\Z$.
\end{proposition}
\begin{proof}
The layers at levels $0,1,2$ have sizes $1,3,1$. All three polar forms
vanish, and the quadratic forms are $x$, $x_1+x_2+x_3$ and $x$,
respectively. In the coordinate basis of the middle dual radical the
incident arrows have columns
\[
 v_t=(1,1,t\bmod2)\trans,\qquad w=(1,1,1)\trans .
\]
Here $v_1=w$, whereas $v_2+w=(0,0,1)\trans$ is independent of $w$.
Thus $(\rank L,\rank N,j)=(1,1,t)$. The common image contributes
$2-t$ copies of $I[1,3]$, and the complement of the image sum contributes
$3-t$ copies of $I[2,2]$. The resulting decompositions are
\begin{align}
 \RR_2(B_1,D)&\simeq I[1,3]\oplus I[2,2]^{\oplus2},\label{eq:five-barcode1}\\
 \RR_2(B_2,D)&\simeq I[1,2]\oplus I[2,3]\oplus I[2,2].\label{eq:five-barcode2}
\end{align}
Primitivity forces any final relabelling between the two matrices to
preserve $D$, so the distinct barcodes obstruct mutation equivalence.
Equation~\eqref{eq:five-delta} also follows from the three odd layer
sizes by Corollary~\ref{cor:range}.

For the integral congruences take
\begin{equation}
 X=\begin{pmatrix}
 1&0&0&0&0\\0&1&-1&1&1\\0&0&4&1&0\\
 0&0&-4&0&1\\0&0&1&0&0
 \end{pmatrix},
 \qquad X\trans(DB_1)X=DB_2,
 \label{eq:congruence-certificate}
\end{equation}
and
\begin{equation}
 P=\begin{pmatrix}
 1&0&2&2&2\\0&1&-1&-1&-2\\0&0&1&0&2\\
 0&0&0&1&-2\\0&0&0&0&1
 \end{pmatrix},\qquad
 J=\begin{pmatrix}0&1\\-1&0\end{pmatrix}.
 \label{eq:normal-certificate}
\end{equation}
Multiplication gives $\det X=\det P=1$ and
$P\trans(DB_1)P=2J\oplus4J\oplus[0]$. This yields~\eqref{eq:five-snfDB}
and shows that both $B_t$ have rank four.

For the Smith form of $B_t$, the first row vanishes modulo two, rows
$2,3,4$ span $\langle e_1^{\mathsf T}\rangle$, and the last row is
$(1,1,1,1,0)$. Thus $\rank_{\F_2}\overline B_t=2$. If
$s_1\mid s_2\mid s_3\mid s_4$ are the positive Smith factors and
$\Delta_k=s_1\cdots s_k$ is the gcd of the order-$k$ minors, then
$2\mid s_3$, $2\mid s_4$, and hence $2\mid\Delta_3$, $4\mid\Delta_4$.
The following minors attain the required bounds.
\begin{center}
\begin{tabular}{ccccc}
\toprule
Matrix & Order & Rows & Columns & Determinant\\
\midrule
$B_1,B_2$ & $2$ & $(2,5)$ & $(1,2)$ & $1$\\
$B_1$ & $3$ & $(2,4,5)$ & $(1,2,3)$ & $-2$\\
$B_2$ & $3$ & $(1,2,5)$ & $(1,2,4)$ & $-2$\\
$B_1$ & $4$ & $(2,3,4,5)$ & $(1,2,3,4)$ & $4$\\
$B_2$ & $4$ & $(1,2,4,5)$ & $(1,2,4,5)$ & $4$\\
\bottomrule
\end{tabular}
\end{center}
Thus the nonzero determinantal divisors are $1,1,2,4$, proving
\eqref{eq:five-snfB}. In both matrices the column gcds are $(1,1,1,1,2)$.
At each vertex the incident weights $|b_{ij}b_{ji}|$ have gcd two, so
the invariant of~\cite[Theorem~1.3]{Seven2013} also agrees.
\end{proof}

Two additional features distinguish this pair. Its row gcds are
$(2,1,1,1,1)$ and $(2,1,1,2,1)$, respectively. Moreover, the restriction
of the middle quadratic form is the covector $(1,1,1)$, so it equals
$v_t$ precisely for $t=1$. The left edge alone therefore distinguishes
the two quadratically decorated systems. To make both individual edges
isomorphic, we enlarge the middle layer by an alternating plane and
arrange that the quadratic form vanish on its radical.

\begin{proposition}
\label{prop:stabilized-pair}
There are two complete acyclic matrices with primitive symmetrizer
$\widetilde D=\diag(1,2,2,2,2,2,4)$ and distinct $2$-adic radical
barcodes. Their restrictions to each adjacent pair of layers are
isomorphic as quadratically decorated systems. Their labelled row,
column and incident-weight gcds agree, their Smith forms agree, and their
associated integral skew forms are congruent.
\end{proposition}
\begin{proof}
Let $v_t=(1,1,t,t,t)\trans$, $w=(1,1,1,1,1)\trans$ and let $L$ be the
skew-symmetric $5\times5$ matrix whose successive upper rows are
$(2,2,3,3)$, $(2,3,3)$, $(1,1)$ and $(1)$. Define
\[
 G^{(7)}_t=\begin{pmatrix}
 0&2v_t\trans&4\\-v_t&L&2w\\-1&-w\trans&0
 \end{pmatrix},\qquad t=1,2.
\]
All upper entries are positive, and $\widetilde D G^{(7)}_t$ is
skew-symmetric. The row, column and incident-weight gcds are respectively
\[
 (2,1,1,1,1,1,1),\qquad(1,1,1,1,1,1,2),\qquad(2,1,1,1,1,1,2)
\]
for both $t$.

Let $s_1,\ldots,s_5$ be the middle coordinate vectors. For
$1\le i\le3$, put $r_i=s_i+s_4+s_5$. Over $\F_2$ we have
\[
 \overline Ls_i=\overline L(s_4+s_5)=s_4+s_5,
 \qquad \overline L_{\{4,5\},\{4,5\}}=
 \begin{pmatrix}0&1\\1&0\end{pmatrix}.
\]
Thus the independent $r_i$ lie in the kernel, and the displayed minor
shows $\rank\overline L=2$. In particular,
$R=\langle r_1,r_2,r_3\rangle$. Within the support $\{i,4,5\}$ all
three edge entries are odd. Consequently
\[
 q(r_i)=q(s_i)+q(s_4)+q(s_5)
      +\overline L_{i4}+\overline L_{i5}+\overline L_{45}
      =3+3=0\quad\text{in }\F_2.
\]
The restriction $q|_R$ is linear, hence zero. Evaluating the two
incident covectors on the same basis gives
\[
 (v_t^{\mathsf T}r_i)_{i=1}^3=(1,1,t\bmod2),
 \qquad (w^{\mathsf T}r_i)_{i=1}^3=(1,1,1)
 \quad\text{over }\F_2 .
\]
Use the complement $H_0=\langle s_4,s_5\rangle$. For $r\in R$ and
$h\in H_0$ we have $q(r+h)=q(h)$, so $g\oplus 1_{H_0}$ is an
isometry for every $g\in\mathrm{GL}(R)$. Since the dual action is
transitive on the nonzero covectors, the left edges are isomorphic as
quadratically decorated systems. The right edges are identical.
The joint ranks are one and two, respectively. Theorem~\ref{thm:barcode}
and the common primitive symmetrizer now give mutation inequivalence.

Place $B_t$ on indices $(1,2,3,4,7)$ and $J$ on $(5,6)$, with zeros
between the two blocks, to form $C_t$. Put $Y=\diag(1,M,1)$, where
\[
 M=\begin{pmatrix}
 1&0&0&0&0\\0&1&0&0&0\\0&0&1&1&1\\
 1&1&1&2&1\\-1&-1&-1&-1&0
 \end{pmatrix}.
\]
To check the change of basis, set $u=(1,1,t,0,0)\trans$,
$z=(1,1,1,0,0)\trans$ and let $L_0$ be the central $5\times5$ block
of $C_t$. Direct multiplication gives
\[
 \det M=1,\qquad M\trans u=v_t,\qquad M\trans z=w,
 \qquad M\trans L_0M=L .
\]
These identities give $G^{(7)}_t=Y\trans C_tY$. As
$Y\widetilde D=\widetilde DY$, the same change of basis gives
$\widetilde D G^{(7)}_t=Y\trans(\widetilde D C_t)Y$. Reordering the
two blocks then gives $(DB_t)\oplus2J$. Applying
Proposition~\ref{prop:cross-pair} to the two direct sums gives the
claimed congruence and
\[
 \SNF(G^{(7)}_t)=\diag(1,1,1,1,2,2,0),\qquad
 \SNF(\widetilde D G^{(7)}_t)=\diag(2,2,2,2,4,4,0).
\]
\end{proof}

The same comparison holds for two matrices whose displayed orientations
contain a directed cycle. Put $H=\diag(1,-1,1,1,1,1,1)$ and replace each
$G^{(7)}_t$ by $HG^{(7)}_tH$. The sign reversal at vertex $2$ creates
$1\to3\to2\to1$. Since $H\equiv I_7\pmod2$, both decorated systems
retain their original isomorphism types. Row and column sign changes
preserve the three gcd lists and the Smith forms, and $H$ commutes with
$\widetilde D$.

\begin{corollary}
\label{cor:strict-refinement}
At fixed $D$, $(\det B,\LL_2^q(B,D))$ refines $(\det B,\QQ_D(B))$,
strictly for $D=\diag(1,2,2,2,4)$. The data consisting of $D$, the
integral congruence class of $DB$, $\SNF(B)$, the individual quadratic
layers and the separate arrow ranks can correspond to different radical
barcodes.
\end{corollary}
\begin{proof}
The map
$(\det B,\LL_2^q(B,D))\mapsto(\det B,([q_a])_a)$
forgets precisely the pairings up to isomorphism. The two matrices of
Proposition~\ref{prop:cross-pair} have determinant zero and agree on all
the indicated data, while~\eqref{eq:five-barcode1}
and~\eqref{eq:five-barcode2} give different barcodes.
\end{proof}

\begin{remark}
\label{rem:minimum}
At any prime $p$, five vertices are necessary for different joint ranks at
fixed $D$, fixed separate ranks and fixed integral congruence class of
$DB$. Indeed, both incident pairings must be nonzero and the larger joint
rank requires a middle radical of dimension at least two. In size at most
four the only possible layer sizes are $(1,2,1)$, at levels $a<b<c$.
The middle alternating forms on a two-dimensional space have rank
zero or two. Since the fixed separate ranks are positive for both
systems, each middle radical is nonzero and hence two-dimensional.

Order the indices by layer, write $d_i=p^{v_i}u_i$ and put $S=DB$. The
middle covectors are the reductions of
$\xi=(u_2b_{21},u_3b_{31})$ and $\eta=(u_4b_{42},u_4b_{43})$. We have
$(S_{12},S_{13})=-p^b \xi$ and $(S_{24},S_{34})=-p^c \eta$.
Also $S_{14}=-d_4 b_{41}$ is divisible by $p^c$. The middle
alternating form vanishes, so $u_2b_{23}\equiv0\pmod p$ and
$S_{23}=p^b u_2b_{23}$ is divisible by $p^{b+1}$. Therefore
\[
 \frac{\operatorname{Pf}(S)}{p^{b+c}}
 =\frac{S_{12}S_{34}-S_{13}S_{24}+S_{14}S_{23}}{p^{b+c}}
 \equiv \xi_1\eta_2-\xi_2\eta_1\pmod p .
\]
The residue on the right is the determinant of the two middle
covectors. Since both are nonzero, its vanishing is equivalent to
joint rank one, and its nonvanishing to joint rank two. For a
unimodular $P$,
$\operatorname{Pf}(P\trans SP)=\det(P)\operatorname{Pf}(S)$.
Thus the two ranks cannot occur in the same integral congruence class
in size four. The lower bound
is attained by Proposition~\ref{prop:cross-pair} at $p=2$ and by
Proposition~\ref{prop:odd-sign} below at odd primes. Without the integral
congruence requirement, Theorem~\ref{thm:main-barcode}\textup{(ii)} already
realizes both joint ranks on three layers of sizes $(1,2,1)$.
\end{remark}

\subsection{Sign dependence at odd primes}

At $p=2$ the entrywise absolute values determine the decorated system
for fixed $D$. At an odd prime reversing a single edge can change the
joint rank.

\begin{proposition}
\label{prop:odd-sign}
For an odd prime $p$, let $D_p=\diag(1,p,p,p,p^2)$ and
\[
 B_\varepsilon^{(p)}=\begin{pmatrix}
 0&\varepsilon p&p&p&p^2\\
 -\varepsilon&0&p&p&p\\
 -1&-p&0&p&p\\
 -1&-p&-p&0&p\\
 -1&-1&-1&-1&0
 \end{pmatrix},\qquad \varepsilon\in\{1,-1\}.
\]
These two complete acyclic matrices have the same entrywise absolute
values, $2$-adic decorated system and Smith form. Their integral skew
forms $D_pB_\varepsilon^{(p)}$ are congruent. Their $p$-adic barcodes
distinguish their mutation classes.
\end{proposition}
\begin{proof}
The displayed $D_p$ is primitive. The vertex orders $1,2,3,4,5$ and
$2,1,3,4,5$ are acyclic for $\varepsilon=1$ and $-1$, respectively.
The reductions modulo two agree. At $p$ all three alternating forms
vanish and the middle covectors, up to a common sign, are
$(\varepsilon,1,1)$ and $(1,1,1)$. Their joint rank is one for
$\varepsilon=1$ and two for $\varepsilon=-1$.

Write $B=B_\varepsilon^{(p)}$. Modulo $p$, rows $2,3,4$ span the first
coordinate line, row $1$ vanishes and row $5$ is independent of that
line. Thus $\rank_{\F_p}\overline B=2$. Two integral minors give
\[
 \det B_{(2,5),(1,2)}=\varepsilon,\qquad
 \det B_{(2,3,4,5),(1,2,3,4)}=\varepsilon p^2.
\]
The second minor gives rank at least four over $\mathbb Q$, and the
odd-order alternating matrix $D_pB$ has rank at most four. In the Smith
form, the unit minor forces $s_1=s_2=1$. The remaining positive
factors satisfy $p\mid s_3$, $p\mid s_4$ and $s_3s_4\mid p^2$, so
$\SNF(B)=\diag(1,1,p,p,0)$.

Put $C=D_pB/p$. Since $C_{13}=1$, split off the plane on $e_1,e_3$ by
replacing each remaining $e_j$ with $e_j+C_{3j}e_1-C_{1j}e_3$. The
residual entries are $C_{ij}+C_{3i}C_{1j}-C_{1i}C_{3j}$. In the order
$(2,4,5)$ the residual Gram matrix is
\[
 p\begin{pmatrix}
 0&-\varepsilon&-(\varepsilon+p-1)\\
 \varepsilon&0&p\\
 \varepsilon+p-1&-p&0
 \end{pmatrix}.
\]
Write $f_1,f_2,f_3$ for this residual basis. Replacing $f_3$ by
$f_3-p\varepsilon f_1-\varepsilon(\varepsilon+p-1)f_2$ kills both its
pairings. After division by $p$ they are
$-(\varepsilon+p-1)+\varepsilon^2(\varepsilon+p-1)=0$ and
$p-p\varepsilon^2=0$. The remaining plane has Gram matrix
$-\varepsilon pJ$. Multiplying its second basis vector by
$-\varepsilon$ gives $pJ$. Restoring the overall factor $p$ gives
\[
 D_pB_\varepsilon^{(p)}\cong pJ\oplus p^2J\oplus[0].
\]
\end{proof}

There is also a source-and-sink explanation for this acyclic pair.
By Liu--Pan~\cite[Theorem~3]{LP}, mutation equivalence would give a
sequence of source or sink reversals up to relabelling. For each
$j=2,3,4$, sum the orientation signs along the traversal $(1,j,5,1)$,
using $+1$ when the traversal follows the edge. At a source or sink on
the triangle the two incident signs are opposite, so reversing them
preserves the sum. A relabelling preserving $D_p$ fixes $1$ and $5$ and
permutes the three middle vertices. The multiset of triangle sums is
$\{1,1,1\}$ for $\varepsilon=1$ and $\{-1,1,1\}$ for $\varepsilon=-1$.
These sums are instances of the cycle invariant studied by
Pretzel~\cite{Pretzel} and Macauley and Mortveit~\cite[Section~4]{MM}.

\subsection{Independent arrows and labelled quadratic types}

The ranks of the individual arrows already distinguish a family with
singleton layers. We then examine the information retained by the
quadratic types when all layer radicals vanish.

\begin{corollary}
\label{thm:barcode-family}
For each $n\ge3$ there are $2^{n-1}$ pairwise mutation-inequivalent
complete acyclic matrices with primitive symmetrizer
\begin{equation}
 D_n=\diag(1,2,4,\ldots,2^{n-1}),
 \label{eq:singleton-symmetrizer}
\end{equation}
identical individual $2$-adic quadratic layers and $\delta=0$.
\end{corollary}
\begin{proof}
For $\varepsilon\in\{0,1\}^{n-1}$ choose $t_{i,i+1}=1$ for
$\varepsilon_i=1$, $t_{i,i+1}=2$ for $\varepsilon_i=0$, and
$t_{ij}=2$ for $j>i+1$. Put
\begin{equation}
 b_{ij}=2^{j-i}t_{ij},\qquad b_{ji}=-t_{ij}\qquad(i<j).
 \label{eq:singleton-family}
\end{equation}
Each layer has quadratic form $x\mapsto x$. The arrow between $i$ and
$i+1$ has scalar $\varepsilon_i$. A zero arrow splits the representation into a
direct sum at that edge. The arrows on each resulting run are all
identities on $\F_2$, so each maximal run contributes one interval,
including an isolated vertex as an interval of length one. Thus an
interval contains both $i$ and $i+1$ exactly when $\varepsilon_i=1$.
The ordered valuation labels are fixed by the primitive symmetrizer,
so the barcode recovers the whole vector. Every upper entry is positive, and
Corollary~\ref{cor:range} gives $\delta=0$ because all $n\ge3$ layers
have odd size.
\end{proof}

For the quadratic comparison take
\begin{equation}
 D=\diag(1,3,5,7),\qquad
 B(t)=\begin{pmatrix}
 0&3&0&0\\-1&0&5t&0\\0&-3t&0&7\\0&0&-5&0
 \end{pmatrix},\qquad t\in\{1,2\}.
 \label{eq:four-vertex-pair}
\end{equation}
The entries of $D$ are pairwise coprime. For such a symmetrizer the
alternative residue of Huang--Ma~\cite[Remark~1.5]{HM} is
$\delta'_D(B)=\det S'_D(B)\bmod 4\det D$, where $S'_D(B)$ has diagonal
$2d_i$ and the same off-diagonal entries as $S(B)$.

\begin{proposition}
\label{prop:four-pair}
The matrices in~\eqref{eq:four-vertex-pair} have identical $2$-adic
barcodes with empty interval multiset and different quadratic profiles.
They are mutation inequivalent and satisfy
\begin{equation}
 \det B(t)=105,\qquad \delta(B(t))=1,\qquad
 \delta'_D(B(t))=105\pmod{420}.
 \label{eq:four-pair-invariants}
\end{equation}
\end{proposition}
\begin{proof}
Put $\tau=t\bmod2$. The sole layer has quadratic form
\begin{equation}
 q_\tau(x)=x_1+x_2+x_3+x_4+x_1x_2+\tau x_2x_3+x_3x_4.
 \label{eq:path-quadratic}
\end{equation}
A symplectic basis in paired order is $e_1,e_2,e_3+\tau e_1,e_4$.
Indeed, its two within-pair polar products are one. The only
cross-pair product that might depend on $\tau$ is
$K(e_2,e_3+\tau e_1)=\tau+\tau=0$, and the other three vanish.
The quadratic values in this basis are $1,1,1+\tau,1$. Therefore
\[
 \rad K=0,\qquad \Arf(q_\tau)=1\cdot1+(1+\tau)\cdot1=\tau .
\]
This gives the empty interval multiset and two different quadratic profiles.
Both support paths are connected with primitive symmetrizer $D$, so
Corollary~\ref{cor:profile} precludes mutation equivalence.

Write $B(t)=X(t)D$, where $X(t)$ is the skew-symmetric path matrix with
successive upper entries $1,t,1$. Its Pfaffian is
$X_{12}X_{34}-X_{13}X_{24}+X_{14}X_{23}=1$, giving
$\det B(t)=\det X(t)\det D=105$. As $U_D=105\equiv1\pmod4$, the
nonsingular case of Theorem~\ref{thm:radical-formula} gives
$\delta(B(t))=1$. Furthermore
$S'_D(B(t))=D^{1/2}S(X(t))D^{1/2}$. The consecutive leading
determinants of the tridiagonal matrix $S(X(t))$, including the empty
one, are
\[
 1,\quad 2,\quad 3,\quad 6-2t^2,\quad 9-4t^2.
\]
Indeed, an off-diagonal entry $w$ gives the recurrence
$d_k=2d_{k-1}-w^2d_{k-2}$. Hence
$\det S'_D(B(t))=105(9-4t^2)\equiv105\pmod{420}$.
\end{proof}

Finally, take $r\ge1$ and let each $I_a$ consist of four consecutive
indices with symmetrizer entry $2^a$, in increasing order of $a$. Thus
\begin{equation}
 D_r=\bigoplus_{a=0}^{r-1}2^a\operatorname{Id}_4.
 \label{eq:four-block-symmetrizer}
\end{equation}
For $\theta=(\theta_0,\ldots,\theta_{r-1})\in\{1,2\}^r$, form a path
matrix $B_\theta$ with successive upper entries $1,\theta_a,1$ and
their negatives below the diagonal within each $I_a$. The edge from
the last vertex of $I_a$ to the first vertex of $I_{a+1}$ has forward
and reverse entries $2$ and $-1$. All other entries are zero.

\begin{proposition}
\label{prop:profile-family}
The $2^r$ matrices $B_\theta$ are connected, acyclic and pairwise
mutation inequivalent, with common primitive symmetrizer $D_r$. Their
layer radicals vanish and
\begin{equation}
 \det B_\theta=1,\qquad \SNF(B_\theta)=I_{4r},\qquad \delta(B_\theta)=1.
 \label{eq:profile-family-invariants}
\end{equation}
Their unlabelled odd-weight quadratic forms have exactly two isometry
types.
\end{proposition}
\begin{proof}
Across a connecting edge the equality $2^a\cdot2=2^{a+1}\cdot1$
verifies the symmetrizer relation. The diagonal entries of $D_r$ have
gcd one, and the support is connected. To compute the determinant,
expand the zero-diagonal tridiagonal matrix at the first vertex of
the path and repeat on the remaining path. At each step the factor is
$-b_{2i-1,2i}b_{2i,2i-1}=1$, so
\[
 \det B_\theta=\prod_{i=1}^{2r}(-b_{2i-1,2i}b_{2i,2i-1})=1.
\]
This gives $\SNF(B_\theta)=I_{4r}$. On layer $a$ the quadratic form
is~\eqref{eq:path-quadratic} with $\tau=\theta_a\bmod2$. All the
layers are nonsingular and $U_{D_r}=1$, so
Theorem~\ref{thm:radical-formula} gives
$\delta(B_\theta)=(-1)^{2r}U_{D_r}=1$. Since
$\Arf(q_a)=\theta_a\bmod2$, the labelled vector of Arf invariants
recovers every $\theta_a$. Primitivity forces any final relabelling
to preserve the layers, proving mutation inequivalence.

Each connecting edge has even weight. The unlabelled odd-weight form
is therefore the orthogonal sum of the $r$ layer forms and has Arf
invariant $\sum_a\theta_a\bmod2$. Both parities occur. In dimension
$4r$ this gives two nonsingular quadratic isometry types, so for
$r\ge2$ the unlabelled form identifies distinct labelled profiles.
\end{proof}

\section{The determinant projection}
\label{sec:localization}

Throughout this section $p=2$. By~\eqref{eq:integral-determinant}, we may
compute $\delta(B)$ from the integral companion $A=A(B)$.
Permutations preserving each valuation layer contribute a product of
local determinants. To identify the remaining terms modulo four, we
first compute the local factors and then group the cycles of each
permutation with their reversals.

\subsection{Local determinants and cross-layer transpositions}

For each occupied level $a$, put
\[
 \Delta_a=\det A[I_a]\pmod4,\qquad h_a=\det K_a\in\F_2 .
\]
The local computation is the even-diagonal symmetric determinant
criterion of Seven--\"Unal~\cite[Corollary~1.3]{SU}, applied after
multiplication by the odd parts of the symmetrizer entries. We give the
argument because this multiplication affects the odd determinant residue.

\begin{lemma}
\label{lem:local-determinant}
Let $r_a=\dim R_a$. If $r_a=1$, write $z_a$ for the nonzero vector of
$R_a$. Then
\begin{equation}
 \Delta_a\equiv
 \begin{cases}
 (-1)^{|I_a|/2}\displaystyle\prod_{i\in I_a}u_i,&r_a=0,\\
 2q_a(z_a),&r_a=1,\\
 0,&r_a\ge2
 \end{cases}
 \pmod4 .
 \label{eq:local-determinant}
\end{equation}
\end{lemma}
\begin{proof}
For a symmetric integral matrix $H$ with even diagonal, put
$K=H\bmod2$. For $x$ over $\F_2$, choose an integral lift $\widetilde x$
and set $q_H(x)=\widetilde x\trans H\widetilde x/2\bmod2$. Its
numerator is even, and
\[
 \frac{(\widetilde x+2y)\trans H(\widetilde x+2y)
             -\widetilde x\trans H\widetilde x}{2}
 =2y\trans H\widetilde x+2y\trans Hy .
\]
Thus $q_H$ is well defined and polarization gives
$q_H(x+y)-q_H(x)-q_H(y)=x\trans Ky$.

Write $\rank K=2s$ and $c=\dim\ker K$. Choose a symplectic basis for
a complement to $\ker K$ and adjoin a basis of $\ker K$. Lift these
vectors to the columns of $P$. Then $\det P$ is odd and
$\det(P\trans HP)=(\det P)^2\det H\equiv\det H\pmod4$.
The $s$ diagonal blocks $H_j$ of size two corresponding to the
symplectic pairs have even diagonal and odd off-diagonal entries.
The remaining $c\times c$ diagonal block $G$ is even entrywise, as
are all entries joining different blocks. A permutation that sends
an index out of one block must also send an outside index into it.
Its term therefore contains at least two even factors. Consequently
\[
 \det H\equiv\Bigl(\prod_{j=1}^s\det H_j\Bigr)\det G
          \equiv(-1)^s\det G\pmod4 .
\]
For $c=0$ we have $\det G=1$. For $c=1$, if $z$ spans the radical,
then $G_{11}\equiv 2q_H(z)\pmod4$. For $c\ge2$, $2^c\mid\det G$.

Now set $H=\diag(u_i:i\in I_a)A[I_a]$. The identity $DA=(DA)\trans$
shows that $H$ is symmetric. Its diagonal is $(2u_i)_{i\in I_a}$,
and $H\bmod2=K_a$. In the given coordinates,
\[
 q_H(x)=\sum_{i\in I_a}u_ix_i^2+
        \sum_{\substack{i<j\\i,j\in I_a}}u_ib_{ij}x_ix_j=q_a(x)
        \quad\text{in }\F_2 .
\]
Finally $\det H=(\prod_{i\in I_a}u_i)\det A[I_a]$. Every odd
integer is its own inverse modulo four, and multiplying an even residue
by any odd integer fixes it. These facts give~\eqref{eq:local-determinant}.
\end{proof}

We now allow permutations to meet more than one layer. Following the
grouping in~\cite[proof of Lemma~4.1]{Tang}, retain the fixed points
and transpositions of a permutation and reverse each cycle of length at
least three independently. The resulting group of determinant terms has
a common permutation sign.

\begin{lemma}
\label{lem:cycle-parity}
A grouped contribution to $\det A$ with $f$ fixed points and $c$ cycles
of length at least three is divisible by $2^{f+c}$. Simultaneously
changing the signs of $A_{ij}$ and $A_{ji}$ preserves $\delta(B)$.
At fixed $D$ the residue depends only on the parities of the parameters
$t_{ij}$ in~\eqref{eq:parameters}.
\end{lemma}
\begin{proof}
For a cycle $C=(i_1,\ldots,i_\ell)$, with $i_{\ell+1}=i_1$, let
$P_A(C)=\prod_{s=1}^\ell A_{i_s i_{s+1}}$. Weighted symmetry gives
\[
 P_A(C^{-1})=
 \Bigl(\prod_{s=1}^{\ell}d_{i_s}/d_{i_{s+1}}\Bigr)P_A(C)=P_A(C).
\]
With $M$ the set of transpositions and $\mathcal C$ the set of long
cycles, the grouped contribution is therefore
\[
 \sgn(\pi)\,2^{f+c}
 \prod_{\{i,j\}\in M} A_{ij}A_{ji}
 \prod_{C\in\mathcal C}P_A(C).
\]
A simultaneous sign change preserves a transposition product and can
only negate a doubled long-cycle contribution. In a transposition the
parameter $t=t_{ij}$ occurs as $t^2$, so replacing it by $t+2$ changes
the product by a multiple of $(t+2)^2-t^2=4(t+1)$. In a long cycle
it occurs once, in a term already divisible by two. Thus replacing
any parameter by an integer of the same parity preserves the sum
modulo four.
\end{proof}

Under a relabelling, reversing the order of two indices changes the
signs of the corresponding two companion entries relative to the
permuted companion. Lemma~\ref{lem:cycle-parity} shows directly that
these changes preserve its determinant modulo four.

For fixed $D$, $B\bmod2$ determines the parameter parities, since the two
coefficients $d_i/g_{ij}$ and $d_j/g_{ij}$ in~\eqref{eq:parameters}
are coprime. To extract the individual cross-layer contributions, use
the column vector $c_a$ of principal cofactors
\begin{equation}
 c_a(i)=\det K_a[I_a\setminus\{i\}]\in\F_2
 \qquad(i\in I_a).
 \label{eq:cofactor-data}
\end{equation}
The determinant of the empty matrix is one.

\begin{proposition}
\label{prop:localization}
With products over occupied levels,
\begin{equation}
 \delta(B)\equiv\prod_a\Delta_a+
 2\sum_{\substack{a\ge0\\I_a,I_{a+1}\ne\varnothing}}
 c_{a+1}\trans\overline B_{a+1,a}c_a
 \prod_{b\ne a,a+1}h_b\pmod4 .
 \label{eq:localization}
\end{equation}
The coefficient multiplying $2$ is evaluated in $\F_2$.
\end{proposition}
\begin{proof}
The directed product of a long cycle visiting two layers is even by
Lemma~\ref{lem:cycle-valuation}. Its reversal supplies another factor
of two. For transpositions, \eqref{eq:transposition-valuation} shows
that either two cross-layer pairs or a single pair across a gap of at
least two force divisibility by four. The permutations staying within
the layers contribute exactly $\prod_a\Delta_a$. Every remaining
group that can survive has a unique cross-layer transposition
$\{i,j\}$ with $i\in I_a$, $j\in I_{a+1}$, and all its other
cycles stay within the layers.

Write $b_{ij}=2v$. Weighted skew-symmetry gives
$u_i v=-u_jb_{ji}$ and hence $v\equiv b_{ji}\pmod2$. The signed
factor of this transposition is
\[
 -A_{ij}A_{ji}=b_{ij}b_{ji}=2v b_{ji}
   \equiv2b_{ji}^2\equiv2b_{ji}\pmod4 .
\]
After deleting $i,j$, the sum over the remaining permutations factors
as a product of principal determinants within layers. Since the
transposition factor is even, we may reduce this product modulo two.
Here $A[I_b]\bmod2=K_b$ because $U_b=I$ over $\F_2$, and we obtain
\[
 c_a(i)c_{a+1}(j)\prod_{b\ne a,a+1}h_b .
\]
Summation over $i,j$ and $a$ gives~\eqref{eq:localization}.
\end{proof}

The cofactor expression has an intrinsic interpretation on the radicals.
Over $\F_2$ even the choice of a generator of a radical line is unique.

\begin{proof}[\textbf{Proof of Theorem~\ref{thm:radical-formula}}]
Let $K$ be alternating over $\F_2$. In corank at least two, every
minor of codimension one vanishes. In corank zero, the order of $K$ is
even, and every principal minor of codimension one is the determinant
of an odd-order alternating matrix, hence zero. In corank one, write
$\ker K=\langle z\rangle$. Some minor of codimension one is nonzero,
so $\adj(K)\ne0$. The identities
\[
 K\adj(K)=\adj(K)K=0,\qquad \ker K=\ker K\trans=\langle z\rangle
\]
force $\adj(K)$ to be a nonzero scalar multiple of $zz\trans$. The
only possible scalar is one, and $z_i^2=z_i$. Thus
\[
 c_a=\begin{cases}z_a,&r_a=1,\\0,&r_a\ne1,\end{cases}
 \qquad h_a=\begin{cases}1,&r_a=0,\\0,&r_a>0.\end{cases}
\]

It follows that the sum in~\eqref{eq:localization} can contribute only
if the sole singular layers are $a,a+1$ and have corank one. Then
\[
 c_{a+1}\trans\overline B_{a+1,a}c_a
   =\beta_{a,a+1}(z_a,z_{a+1}),\qquad
 \Delta_a\Delta_{a+1}\equiv0\pmod4.
\]
In every other case only the product of local determinants contributes.
If all layers are nonsingular, Lemma~\ref{lem:local-determinant}
gives $\prod_a\Delta_a=(-1)^{n/2}U_D$ modulo four. If a single layer
of corank one is the only singular layer, its even residue
$2q_a(z_a)$ is unchanged by the odd factors from the other layers.
A corank of at least two gives a zero factor, and any two singular
layers give a product of two even factors. These cases
prove~\eqref{eq:radical-formula}. Theorem~\ref{thm:main-system} preserves the evaluations of $q_a$ and
$\beta_{a,a+1}$, and $U_D$ is preserved under mutation and simultaneous
relabelling.
\end{proof}

\subsection{Attainment at fixed symmetrizer}

The pointwise formula imposes cardinality restrictions on the layers
whenever the determinant residue is nonzero. Matching the vertices
within their layers gives representatives attaining every allowed value.

\begin{proof}[\textbf{Proof of Corollary~\ref{cor:range}}]
Since $K_a$ has even rank,
\begin{equation}
 r_a=|I_a|-\rank K_a\equiv |I_a|\pmod2.
 \label{eq:radical-parity}
\end{equation}
A nonzero value in the first, second or third case
of~\eqref{eq:radical-formula} therefore requires, respectively,
no odd-cardinality layers, exactly one such layer, or two such layers
at consecutive numerical levels. This gives the inclusions
in~\eqref{eq:exact-range}.

For attainment, use the matching construction
of~\cite[Sections~3--4]{Tang}. Pair vertices within each layer, leaving
one vertex free in every odd-cardinality layer. Set $t_{ij}=1$ on each
matched edge and zero elsewhere. Within a layer both coefficients in
\eqref{eq:parameters} are odd, so each pair contributes the alternating
block $\left(\begin{smallmatrix}0&1\\1&0\end{smallmatrix}\right)$ to $K_a$.
If every layer has even size, all blocks are nonsingular and we obtain
$(-1)^{n/2}U_D$. If exactly one vertex $i$ is free, its coordinate vector
spans the only radical and $q_a(e_i)=1$, giving $\delta(B)=2$. If the only free vertices
are $i\in I_a$ and $j\in I_{a+1}$, put $t_{\{i,j\}}=1$ as well.
This leaves the layer forms unchanged. Since $v_j=v_i+1$, the entry
$b_{ji}$ is odd by~\eqref{eq:edge-valuation}, so that
$\beta_{a,a+1}(e_i,e_j)=1$ and $\delta(B)=2$.

For $n\ge2$ take all parameters zero to obtain $\det A=2^n\equiv0\pmod4$.
In each construction, including this last one, replace every zero
parameter by two. Lemma~\ref{lem:cycle-parity} preserves the residue,
and~\eqref{eq:parameters} makes every entry strictly above the diagonal
positive. For $n=1$ the companion is $[2]$.
\end{proof}

Tang~\cite[Proposition~3.2]{Tang} describes the even-order range
through the sharp bound $v_2(\det B)\ge\mu(D)$, where $v_2(0)=+\infty$.
To compare the two criteria, sort the valuations as
$v_{(1)}\le\cdots\le v_{(2m)}$ and write
$N_h=\#\{i:v_i\le h\}$. Then
\[
 \mu(D)=\sum_{j=1}^m(v_{(2j)}-v_{(2j-1)})
        =\sum_{h\ge0}(N_h\bmod2).
\]
Indeed the cut after $h$ separates a consecutive pair
$(v_{(2j-1)},v_{(2j)})$ precisely when $N_h$ is odd, and then it
separates exactly one pair. With $N_{-1}=0$, the parity changes
between $N_{h-1}$ and $N_h$ precisely at $h\in O(D)$. Thus
$\mu(D)=0$ is equivalent to $O(D)=\varnothing$, and $\mu(D)=1$ is
equivalent to $O(D)=\{a,a+1\}$ for some $a$.

To see the bound directly, recall that the Pfaffian of an alternating
matrix of order $2m$ is a signed sum over perfect matchings of its
index set. Each matching $M$ contributes one product of $m$ entries,
one for each matched pair. Order the
quantities $\max(v_i,v_j)$, $\{i,j\}\in M$, as
$w_1\le\cdots\le w_m$. The first $j$ edges use $2j$ distinct
vertices of valuation at most $w_j$, so $w_j\ge v_{(2j)}$. Since
$(DB)_{ij}=\lcm(d_i,d_j)t_{ij}$ for $i<j$, the corresponding
Pfaffian term has valuation at least $\sum_jw_j\ge\sum_jv_{(2j)}$.
The same lower bound holds for the Pfaffian. The identity
$\operatorname{Pf}(DB)^2=(\det D)\det B$ now gives
\[
 v_2(\det B)\ge 2\sum_{j=1}^m v_{(2j)}-\sum_{i=1}^{2m}v_i=\mu(D).
\]
Pair consecutive vertices in the sorted valuation order and use
parameter one on these edges and zero elsewhere. The unique nonzero
matching has $w_j=v_{(2j)}$ for all $j$, which gives equality.

For instance, in size four the diagonal lists $(1,1,1,d)$ with
$d=1,3,2,4$ yield, in that order, $\{0,1\}$, $\{0,3\}$,
$\{0,2\}$, and $\{0\}$. The first two lists differ in $U_D\bmod4$.
In the last two, the odd-cardinality layers are at distances one and
two. The list $(1,2,4,8)$ has four odd-cardinality layers and forces
zero. The list $(1,1,2,2,4)$ has just one and gives $\{0,2\}$.

\subsection{The two parities}

In even and odd order, different parts of the layer system enter
the pointwise formula. The following consequence specifies which
data suffice in each parity.

\begin{corollary}
\label{cor:parity-factors}
For fixed $D$ in even size, the labelled radical barcode determines
$\delta(B)$. In odd size,
\begin{equation}
 \delta(B)\equiv\prod_a\Delta_a\pmod4,
 \label{eq:odd-factorization}
\end{equation}
and the labelled quadratic profile $\QQ_D(B)$ determines the residue.
\end{corollary}
\begin{proof}
Formula~\eqref{eq:barcode-dimensions-ranks} recovers $r_{a_j}$ and
$\rho_j$ from the intervals covering the vertex and the edge, respectively.
By
\eqref{eq:radical-parity}, $n\equiv\sum_a r_a\pmod2$. In even
order this excludes the case of a single radical line with all other
layers nonsingular. In the case of two radical lines in neighbouring
numerical levels, the pairing is a $1\times1$ matrix over $\F_2$
whose entry equals the arrow rank $\rho_j$. The barcode and the
valuation labels determine each quantity needed in~\eqref{eq:radical-formula}
once $D$ is fixed.

In odd order the parity excludes both the all-nonsingular case and
the case of exactly two radical lines with nonsingular complement.
The sum in~\eqref{eq:localization} therefore vanishes. By
Lemma~\ref{lem:local-determinant}, the product is two precisely when a
single layer of corank one is the only singular layer and its quadratic
restriction to the radical is nonzero. The quadratic profile detects
these conditions.
\end{proof}

Tang uses the same cycle grouping to prove vanishing when at least three
layers have odd cardinality~\cite[Lemma~4.1]{Tang}. Formula
\eqref{eq:odd-factorization} computes the residue for any individual
odd-order matrix. The criterion can also be read from its diagram weights.

\begin{corollary}
\label{cor:odd-graph}
Let $n$ be odd. Form the graph with edge $\{i,j\}$ whenever
$|b_{ij}b_{ji}|$ is odd. Let $Q$ be its binary quadratic form with
$Q(e_i)=1$ at every coordinate and polar matrix equal to its adjacency
matrix. If $R$ is the polar radical, then $\delta(B)=2$ precisely when
$\dim R=1$ and $Q|_R\ne0$. Otherwise $\delta(B)=0$.
\end{corollary}
\begin{proof}
By~\eqref{eq:transposition-valuation}, an odd-weight edge lies in a
single layer. There both entries of the pair have the parity of
$t_{\{i,j\}}$. Hence, writing $E$ for the edge set,
\[
 Q(x)=\sum_i x_i+\sum_{\{i,j\}\in E}x_i x_j
     =\sum_a q_a(x|_{I_a}),\qquad R=\bigoplus_aR_a .
\]
Corollary~\ref{cor:parity-factors} gives the assertion. In particular
any orientation of this graph, represented by its skew-symmetric
signed adjacency matrix, gives the same residue, as also follows
from~\cite[Corollaries~1.3 and~1.8]{SU} for that matrix.
\end{proof}

After the edge parities have been computed, the criterion takes
$O(n^3)$ operations over $\F_2$ by Gaussian elimination and, in
corank one, a single quadratic evaluation. For example, the family
of Huang and Ma~\cite[Example~1.6]{HM} has
\[
 D=\diag(1,2,3),\qquad
 B=\begin{pmatrix}
 0&2x_1&3x_2\\-x_1&0&3x_3\\-x_2&-2x_3&0
 \end{pmatrix}.
\]
The level $I_1=\{2\}$ has radical generator $e_2$ with quadratic
value one. On $I_0=\{1,3\}$ the polar matrix is
$\left(\begin{smallmatrix}0&\bar x_2\\\bar x_2&0\end{smallmatrix}\right)$.
Thus $\delta(B)\equiv 2x_2^2\pmod4$. Direct expansion gives
\[
 \det A(B)=8-4x_1^2-6x_2^2-12x_3^2+12x_1x_2x_3 ,
\]
with the same reduction for all $x_1,x_2,x_3\in\Z$.

\begin{example}
\label{ex:odd-barcode-loss}
Casals~\cite[Proposition~1.7]{Casals} constructed integrally congruent
skew-symmetric matrices of every odd order at least three with different
residues. The quadratic criterion for this distinction is explained
in~\cite[Corollary~1.8 and Section~2.5]{SU}. To see it with complete
acyclic support, take $D=I_3$ and
\[
 C=\begin{pmatrix}0&1&2\\-1&0&2\\-2&-2&0\end{pmatrix},\qquad
 C'=\begin{pmatrix}0&1&1\\-1&0&1\\-1&-1&0\end{pmatrix}.
\]
The change of basis $P=I_3+E_{13}-E_{23}$ fixes $e_1,e_2$ and sends
$e_3$ to $e_3+e_1-e_2$. Thus $\det P=1$, and the new entries in
positions $(1,3)$ and $(2,3)$ are both $2-1=1$, giving $P\trans CP=C'$.
Each barcode consists of $I[1,1]$ at valuation zero. For $C$, the
radical generator is $e_3$, with quadratic value one. For $C'$ it is
$(1,1,1)\trans$, with quadratic value $3+3=0$ in $\F_2$. Consequently
$\delta(C)=2$ and $\delta(C')=0$. Directly,
$\det A(C)=8+8-2(1+4+4)=-2$ and $\det A(C')=8+2-2(1+1+1)=4$.
\end{example}

The fixed symmetrizer in the even-order assertion of
Corollary~\ref{cor:parity-factors} is necessary already in size two.
For $d=1,3$ take $D_d=\diag(1,d)$ and
$B_d=\left(\begin{smallmatrix}0&d\\-1&0\end{smallmatrix}\right)$.
Both have a single nonsingular quadratic plane
$q(x)=x_1+x_2+x_1x_2$ at valuation zero. The formula
$\det A(B_d)=4-d$ gives residues $3$ and $1$, respectively. For a
given $D$, at most one pairing rank enters~\eqref{eq:radical-formula}.
Thus the residue cannot detect the relative positions of two pairings
at a common endpoint.

There is a second way to compute the residue in even order.
Tang~\cite[Theorem~1.1]{Tang} expresses it in terms of $\det B$,
and the commentary following~\cite[Theorem~1.4]{TT} also mentions
pairing a permutation with its inverse. The cycle grouping above gives the following
direct proof.

\begin{theorem}
\label{thm:even}
If $n=2m$, then
\begin{equation}
 \delta(B)\equiv(-1)^m\det B\pmod4.
 \label{eq:even-identity}
\end{equation}
\end{theorem}
\begin{proof}
For $A$, Lemma~\ref{lem:cycle-parity} requires $f+c\le1$ for a
grouped contribution to survive. Since $n$ is even, the case $f=1,c=0$
is impossible, and the surviving types are a perfect matching, or
one even cycle of length at least four together with transpositions.

For $B$ a fixed point contributes zero. Weighted skew-symmetry gives
$P_B(C^{-1})=(-1)^{\ell}P_B(C)$ for a cycle of length $\ell$,
so an odd long cycle cancels with its reversal and each even long
cycle supplies a factor two. Two or more even long cycles therefore
give zero modulo four. The same two types suffice in both expansions.

On a perfect matching, each of the $m$ pairs satisfies
$A_{ij}A_{ji}=-b_{ij}b_{ji}$. The contribution for $A$ is exactly
$(-1)^m$ times the one for $B$. In the other type, each off-diagonal
entry of $A$ equals the corresponding entry of $B$ up to sign.
Consequently the grouped products, including permutation signs, are
of the form $2u$ and $\pm2u$. Modulo four, both are congruent to
$(-1)^m2u$. Summing proves~\eqref{eq:even-identity}.
\end{proof}

The same proof permits arbitrary even diagonal entries in $A$ and
simultaneous sign changes on off-diagonal pairs. Tang's weighted
companion congruence~\cite[Lemma~2.2]{Tang} applies more generally
to every integral $A$ with $DA$ symmetric and $A\equiv B\pmod2$.
Together, Theorem~\ref{thm:even} and Corollary~\ref{cor:parity-factors}
show that $\det B$ and the labelled quadratic profile determine the
residue in both parities for fixed $D$.

\section{Further questions}
\label{sec:conclusion}

For a fixed radical barcode in characteristic two,
Proposition~\ref{prop:marked} identifies the remaining isomorphism problem
with the action of the automorphism group of the interval representation
on the tuple of radical functionals, with the quadratic type at each
layer prescribed. An explicit description of these orbits in terms of
interval multiplicities would refine the classification in
Theorem~\ref{thm:main-barcode}. Example~\ref{ex:missing-mark} already
exhibits two different orbits on a quiver with a single arrow.

There is also a question about the layers separated by an occupied
intermediate level. Example~\ref{ex:nonconsecutive} shows that the
corresponding block can change under a mutation that fixes both endpoint
layers. Remark~\ref{rem:filtered-complex} suggests a replacement. Its first
differential uses the block between successive occupied levels. On the next
page, a class can continue only if this first obstruction vanishes. The
higher differentials are defined on the resulting subquotients and are
invariant under filtered chain isomorphism. The question is to express them
in layer coordinates and determine which further mutation classes they
distinguish.

\section*{Data availability}
All matrices and integral congruence certificates used in the examples
are given in the article.

%%\section*{Declaration of generative AI use in manuscript preparation}
%%OpenAI's ChatGPT was used to assist with the organization and English
%%editing of the manuscript, the examination of proof steps, and checks
%%of finite matrix calculations.
% After personally reviewing and editing this version, the author can add:
% The author reviewed and edited the resulting text and takes full
% responsibility for the content of the article.

\end{document}